\documentclass[11pt,a4paper]{article}
\usepackage[T1]{fontenc}
\usepackage[margin=30mm,top=27mm,bottom=28mm,headheight=14pt,headsep=14pt]{geometry}
\usepackage{amsmath,amsthm,graphicx}
\usepackage{newtxtext,newtxmath,microtype,booktabs}
\usepackage{tikz,etoolbox}

\usepackage[hidelinks]{hyperref}
\hypersetup{pdftitle={Simultaneous risk certification and robustness to distributional shift for scenario decisions},pdfauthor={Giuseppe C. Calafiore}}
\newtheorem{theorem}{Theorem}
\newtheorem{lemma}{Lemma}

\newtheorem{proposition}{Proposition}
\theoremstyle{definition}
\newtheorem{definition}{Definition}
\theoremstyle{remark}\newtheorem{remark}{Remark}
\newenvironment{APPENDICES}{\appendix}{}
\newcommand{\FIGURE}[3]{\centering#1\caption{#2}#3}
\usepackage{fancyhdr}
\usepackage[numbers,sort&compress]{natbib}

\usepackage[capitalise,noabbrev,nameinlink]{cleveref}
\Crefname{equation}{Equation}{Equations}
\newcommand{\MPpaper}{\arxiv{2612.34351}}
\newcommand{\PP}{\mathbb P}
\newcommand{\EE}{\mathbb E}
\newcommand{\cZ}{\mathcal Z}
\newcommand{\cB}{\mathcal B}
\newcommand{\cW}{\mathcal W}
\newcommand{\cD}{\mathcal D}
\newcommand{\Fail}{\mathcal F}
\newcommand{\cC}{\mathcal C}
\newcommand{\cA}{\mathcal A}
\newcommand{\Ar}{\mathcal A^{\to}}
\newcommand{\Cr}{\mathcal C^{\to}}
\newcommand{\phir}{\phi^{\to}}
\newcommand{\risk}{\mathcal R}
\newcommand{\Rh}{\widehat{\mathcal R}}
\newcommand{\Rb}{\overline{\mathcal R}}
\newcommand{\ind}{\mathbf 1}
\newcommand{\arxiv}[1]{\href{https://arxiv.org/abs/#1}{arXiv:#1}}
\newcommand{\EoP}{\end{proof}}
\newcommand{\EndMark}{\ensuremath{\star}}
\newif\ifmarkdone
\newcommand{\markhere}{\tag*{\EndMark}\global\markdonetrue}
\newcommand{\PlaceEndMark}{\ifmarkdone\global\markdonefalse\else
  \unskip\nobreak\hfill\penalty50\hskip1em\hbox{}\nobreak\hfill\EndMark
  {\parfillskip=0pt\finalhyphendemerits=0\par}\fi}
\newcommand{\markbelow}{\par\nobreak\vspace{-\belowdisplayskip}\noindent\hbox{}}
\AtEndEnvironment{definition}{\PlaceEndMark}
\AtEndEnvironment{remark}{\PlaceEndMark}
\begin{document}

\title{\bfseries\LARGE Simultaneous risk certification and robustness\\[2pt]to distributional shift for scenario decisions}
\author{Giuseppe C. Calafiore\thanks{Department of Electronics and Telecommunications,
Politecnico di Torino, Corso Duca degli Abruzzi 24, 10129 Torino, Italy.
\href{https://orcid.org/0000-0002-6428-5653}{ORCID 0000-0002-6428-5653}. E-mail \href{mailto:giuseppe.calafiore@polito.it}{giuseppe.calafiore@polito.it}.}}
\date{}
\maketitle
\begin{abstract}
In the scenario approach, the sample used to compute a decision also serves to bound its risk of constraint violation. In this paper, we show that the same sample can also certify the robustness of the decision to distributional shift, as measured by the Wasserstein distance. We determine the exact worst-case risk over a Wasserstein ball centered at the sampling law, in terms of the probabilities that perturbations of each size cause violations. We then construct a distribution-free confidence band for these probabilities, simultaneously for all sizes, with no loss of confidence. The resulting risk bound holds for all Wasserstein radii at once, and is the smallest implied by the band. The band rests on a reduction to one sample compression, and extends to any prescribed family of nested tests. For ordered decision rules, essentially LP-type problems, a sharp binomial bound on the nominal risk holds over the entire family.
\end{abstract}


\section{Introduction}\label{sec:intro}
In many decision problems, a cost $c(x)$ is to be minimized subject to a constraint $f(x,z)\le 0$, where $x$ is the decision variable and $z$ is an uncertain quantity with unknown distribution $P$. In the scenario approach, one draws a sample $S_N$ of $N$ independent observations from $P$ and imposes the constraint for each of the observed values of $z$. Let $x_N$ be the resulting solution. Its \emph{risk} is the probability
\[
                    V_N=P\{z:f(x_N,z)>0\}
\]
that a new observation gives rise to a violated constraint. A basic result of the scenario approach is that $V_N$ can be bounded, with prescribed confidence, using the very observations that determined $x_N$, with no need for a separate validation sample \cite{CC,CG,GC}.

The risk alone, however, does not tell how sensitive the decision is to changes in $z$. Two decisions may have the same risk and yet, for one of them a small perturbation of $z$ may increase the violation probability considerably, whereas for the other it may leave it almost unchanged. In order to quantify this sensitivity, let $d$ be a distance on the space of observations and consider the probability
\[
     F_{x_N}(t)=P\{z:\text{there exists }y\text{ such that }
                    d(z,y)\le t\text{ and }f(x_N,y)>0\}
\]
that a perturbation of size at most $t$ can cause a violation of the constraint at the computed decision $x_N$. At $t=0$ we recover the nominal risk $V_N$.

Bounds on $F_{x_N}(t)$ are available for each radius $t$ fixed in advance \cite{adv,OOD}. In practice, however, one would rather proceed in the opposite direction, that is, specify the risk $\alpha$ that can be tolerated and determine from the data how large a perturbation can be allowed. The radius then depends on the sample, and a bound that is valid for each fixed $t$ need not be valid at a value of $t$ chosen in this way. A similar difficulty arises when the distribution of $z$ changes after the decision has been made. A limit on the average size of the change allows large perturbations on a small fraction of the observations, so that the resulting risk depends on how much probability lies within \emph{each} distance of a violation, and not only on $F_{x_N}(t)$ at a single radius.

As an example, consider a carrier who uses the orders received on $N$ days to assign to each of two routes the smallest number of vans that would have met the demand on all the observed days. Two questions arise naturally about the resulting fleet. First, how many additional orders per day can the carrier accept, irrespective of their allocation to the two routes, if all orders are to be served on at least $90\%$ of the days? Second, how large can the probability of a shortage become if the demand changes by, say, at most one order every six days \emph{on average}? Such a change may amount to six more orders on one day out of 36, possibly on a day on which the vans are nearly full. We shall answer both questions with the same confidence band, computed from the same $N$ days that were used to choose the fleet.

\subsection{Main results}\label{sec:contrib}
Let $Q$ be the law of the future (i.e., post-design) observations. A change of law from $P$ to $Q$ can be described as a displacement of the observations: each value $z$ drawn from $P$ is replaced by a value $y$, possibly chosen at random, in such a way that the new values have law $Q$. We say that $z$ is \emph{moved} to $y$, and we call $d(z,y)$ its \emph{displacement}. The Wasserstein distance $W_1(P,Q)$ is the least average displacement that turns $P$ into $Q$, and we suppose that it is at most $\mu$, which we call the \emph{budget}. The starting point of this paper is the bound of Campi et al.\ \cite{OOD} on the risk under $Q$. Fix a radius $R>0$, and divide the values of $z$ into two groups, depending on whether or not there is a violation within distance $R$ of $z$. The values in the first group, i.e., those for which there exists $y$ with $d(z,y)\le R$ and $f(x_N,y)>0$, have probability $F_{x_N}(R)$ under $P$, by definition. In the worst case, all of them become violations under $Q$. The values in the second group have no violation within distance $R$, and each of them must thus be displaced by more than $R$ in order to become a violation. Since the average displacement is at most $\mu$, this can happen with probability at most $\mu/R$. By adding the two contributions, we obtain that the risk under $Q$ is at most $F_{x_N}(R)+\mu/R$. In \cite{OOD}, the probability $F_{x_N}(R)$ is bounded, with confidence $1-\beta$, using the same sample that determined $x_N$. We provide a tight version of this bound, under the same hypotheses on the decision rule. We next describe the main results and how they are connected.

\emph{The exact risk under a change of law.} The bound $F_{x_N}(R)+\mu/R$ is in general conservative, even if $P$ is known, since it counts all the values within distance $R$ of a violation as violations under $Q$, and it ignores the displacement needed to turn them into violations. In fact, if the nearest violation is at distance $t$ from $z$, a displacement of at least $t$ is needed, which uses part of the budget $\mu$. By accounting for this contribution we can replace $F_{x_N}(R)$ by its average over $(0,R)$, and the result is exact. For every $P$ with finite first moment and every $\mu>0$, and provided that at least one value of $z$ is a violation, we have (\cref{th:robust})
\begin{equation}\label{eq:introexact}
       \sup_{Q:W_1(P,Q)\le\mu} Q\{z:f(x_N,z)>0\}
        \ =\ \min\left\{1,\inf_{R>0}
               \left(\frac{1}{R}\int_0^R F_{x_N}(t)\,dt+\frac{\mu}{R}\right)\right\}.
\end{equation}

\emph{A confidence band at all radii.} Since $P$ is unknown, in order to use the exact expression we need to bound $F_{x_N}(t)$ from the sample at \emph{all} radii $t$, whereas the estimate used in \cite{OOD} refers to one prescribed radius. Our second result is that the latter holds simultaneously for all the radii, at the same confidence level. In order to describe it, we say that an observation $z^{(i)}$ of the sample is \emph{marked} at radius $t$ if it is within distance $t$ of a violation, i.e., if there exists $y$ with $d(z^{(i)},y)\le t$ and $f(x_N,y)>0$. We add to the marked observations as few of the other ones as are needed to recover the solution of the scenario program. We denote by $K_N(t)$ the total number of observations thus collected. An observation that both is marked and helps determine the solution is counted only once, and the additional observations may vary with $t$. We then fix, before sampling, the risk bound $u_j$ that we report when the count is equal to $j$, for each possible value of $j$, with $u_0\le\cdots\le u_N=1$. We call the list $u_0,\ldots,u_N$ a \emph{confidence curve}. Evaluating the curve at the observed counts gives the band $G(t)=u_{K_N(t)}$. For the curve proposed by Garatti and Campi \cite{GC}, which is also the one used in \cite{OOD}, \cref{th:band} states that
\[
           \PP\{F_{x_N}(t)\le G(t)\ \text{for every }t\}\ge 1-\beta,
\]
where $\PP$ refers to the drawing of $S_N$.

\emph{The main result.} If we replace $F_{x_N}$ by $G$ in \eqref{eq:introexact}, we obtain a bound on the risk under a change of law that is computed from the data. Our main result, \cref{th:robust} in \cref{sec:tight}, states that this bound is the tight version of the one in \cite{OOD}, in the following sense. If $P$ is known, the right-hand side of \eqref{eq:introexact} is the exact worst-case risk over the Wasserstein ball, and it is attained by some law $Q$ in the ball whenever every observation has a nearest violation, whereas the bound $F_{x_N}(R)+\mu/R$ is not attained by any $Q$ in the ball, for any $R$ for which it is less than one. If $P$ is unknown, the bound computed from $G$ holds with confidence $1-\beta$ for all $\mu>0$ at once, and it is never larger than the bound $G(R)+\mu/R$ of \cite{OOD}, whatever the choice of $R$. Moreover, no smaller bound can be deduced from the band alone, since there is a law compatible with the band for which the bound is exact at every $\mu>0$.

For the unknown law $P$, the bound may exceed the exact value, since $F_{x_N}$ has to be estimated from the sample. This is the only remaining source of conservatism. Under the assumptions of \cref{th:two}, which include uniqueness of the support (see \cref{sec:nominal}), its effect vanishes as $N$ increases, if $G$ is computed from the upper confidence curve in \cite{GCrc}. More precisely, with confidence $1-\beta$ the bound exceeds the exact value by at most a quantity of order $\sqrt{\log(N/\beta)/N}$, uniformly over all the sampling laws satisfying these assumptions and over all $\mu>0$. Moreover, for the curve of \cite{GC} the confidence level $1-\beta$ cannot be improved in general, even if $\mu$ is fixed in advance (\cref{th:shift}). For the convex scenario programs of \cref{pr:slacks}, the bound is computed for all $\mu>0$ by solving the program once and sorting the slacks of its constraints, each divided by a norm of the coefficients.

\emph{The underlying principle.} The reason why all the radii can be considered at the confidence level of a single one is a reduction to one sample compression (see \cref{sec:compression}). On each sample for which the band underestimates the risk, we select a subcollection of the observations that records one such error, in such a way that deleting any of the remaining observations does not change the selection. We show that, for each sampling law and each confidence curve, the worst probability of an error \emph{anywhere} in the band is equal to the worst probability of error for a single compression (\cref{th:transfer}). The argument uses only the fact that an observation which is marked at radius $t$ is also marked at every larger radius. We therefore state our results for a general \emph{family of tests}, indexed by a scalar level $t$ which expresses how demanding the test is. We denote by $E_t(x)$ the set of the observations that fail the test at level $t$ under the decision $x$, and by $F_x(t)=P(E_t(x))$ its probability, and we require that the family be \emph{nested}, i.e., that $E_s(x)\subseteq E_t(x)$ for $s\le t$. The marked observations are then those that fail the test. In the main instance, considered above, $t\ge0$ is the perturbation radius. Another family is obtained by declaring a failure whenever a loss exceeds a given limit $b$. The test becomes more demanding as the limit is lowered, hence we take $t=-b$.

\emph{The choice of the confidence curve.} The bound on the risk under a change of law can be computed from any valid band, and a smaller band gives a smaller bound. It is therefore of interest to know which confidence curves give a valid band, so that, before sampling, we can choose one that is small at the counts that we expect to observe. We answer this question for the class of \emph{ordered} decision rules, which is formally defined in \cref{sec:order} (\cref{def:ordered}) and includes the scenario programs with ties resolved according to a fixed preference order. A curve is valid for all the ordered rules if and only if it is valid for every decision that is fixed before sampling, in which case $K_N(t)$ is just the number of observations that fail the test (\cref{th:ordered}). In particular, we obtain that
\[
 \sup\PP\{\exists\,t: K_N(t)\le k,\ F_{x_N}(t)>\varepsilon\}
       =\sum_{j=0}^k\binom Nj\varepsilon^j(1-\varepsilon)^{N-j},
\]
for $0\le k<N$ and $0<\varepsilon<1$, where the supremum is over all the ordered rules, the nested families of tests and the sampling laws. This is the same value that holds for the nominal risk alone \cite[Theorem~1]{D}, although the test at which the risk is underestimated may here depend on the sample. When $t$ is the perturbation radius, this result has a direct consequence for the robustness to a change of law. If $k$ and $\varepsilon$ are fixed before sampling then, except with probability at most equal to the above sum, the risk under $Q$ is at most $\varepsilon+\mu/R$ for all $\mu>0$, for all the laws $Q$ with $W_1(P,Q)\le\mu$ and for every radius $R>0$, possibly dependent on the sample, such that $K_N(t)\le k$ for all $t<R$ (see \cref{sec:tight}).

For the general class of rules considered here, not necessarily ordered, we also provide a simple alternative to the curve of \cite{GC}, which can be used in the same way in the bound on the risk under a change of law. Namely, we determine the smallest common margin that can be added to $K_N(t)/N$ in order to obtain a confidence band. This margin is a quantile of the one-sided Kolmogorov--Smirnov statistic (\cref{th:affine}).

\subsection{Relation to earlier work}
\emph{Scenario optimization and sample compression.}
At a feasible solution of a scenario program the observed frequency of violations is zero, no matter how small the sample is. Information about the risk comes instead from the number of constraints that were needed to obtain the solution. For convex programs, the classical feasibility bound of Campi and Garatti \cite{CG}, see also \cite{Cal10}, uses an a priori bound on this number, while in the wait-and-judge approach \cite{WJ} the assessment depends on the number of support constraints observed after solving the problem. When constraints may be repeated, or in the absence of convexity, one uses the size of a subcollection that suffices to reproduce the solution \cite{CGR,GC}. For \emph{ordered} decision rules, in the sense of \cref{def:ordered} below, the sharp bound on the probability that at most $k$ observations suffice and the nominal risk exceeds $\varepsilon$ is given in \cite[Theorem~1]{D}.

Selecting a subcollection of the observations is also the basic operation in \emph{sample compression}, which Margellos et al.\ \cite{MPL} related to the feasibility of scenario solutions. Campi and Garatti \cite{CG23} study the probability that adding a fresh observation to the compressed sample changes the selection, and Paccagnan and Tirlea \cite{PT} proved that a confidence bound for this probability is tight. In our problem, instead, the observations that are needed may change as we vary the test, even though the decision stays the same.

\emph{Choosing the test after observing the data.}
If a second sample, independent of the one used to compute the decision, is available for the assessment, then the decision can be treated as fixed, and its risk can be estimated by standard methods. In prediction, Bates et al.\ \cite{RCPS} use such a calibration sample to choose the size of a prediction set at a prescribed risk level, Angelopoulos et al.\ \cite{LTT} formulate the choice among candidate procedures as a multiple testing problem, and Nguyen et al.\ \cite{Nguyen} give uniform confidence bounds that allow the risk level itself to be chosen after observing the calibration data. For a score fitted independently of these data, the problem reduces to constructing a confidence band for a distribution function \cite{BT}, and the joint law of uniform order statistics gives bounds at all thresholds, as used by Bates et al.\ \cite{BCLRS} for false positive rates and by Snell et al.\ \cite{Snell} for loss quantiles. In a scenario program, however, conditioning on $x_N$ generally destroys the independence of the observations that were used to compute it. The question is then whether the comparison with uniform order statistics can still be used, and which count should replace the number of observations that fail the test.

On the design sample itself, Car\`e et al.\ \cite[Theorem~2 and Section~3.3]{CGC} obtain, for convex min-max scenario programs in $\mathbb R^d$, bounds on the distribution of the cost that hold simultaneously for all cost levels. Their bounds depend on the dimension $d$, whereas those given here depend on the observed count $K_N(t)$ and hold for general nested tests, with no convexity assumption. Campi et al.\ \cite{adv} assess a scenario solution in the presence of adversarial perturbations, and Car\`e et al.\ \cite{post} allow the user to specify a general requirement for assessing the solution. In order to bound the distribution of a cost, the latter consider $h$ prescribed cost levels and extend the bounds to the intermediate ones by monotonicity \cite[Section~V]{post}, with a total probability of error of at most $h\beta$ by the union bound, if $\beta$ is allowed at each level.

\emph{Changes of distribution.}
In data-driven distributionally robust optimization, one often considers a Wasserstein ball centered at the empirical distribution of the sample, which is known, and selects its size so that the ball contains the unknown law $P$ with high confidence \cite{EK}. The size of the ball then accounts for the sampling error, i.e., for the distance between the empirical distribution and $P$. If the law $Q$ of the future observations differs from $P$, a larger ball around the empirical distribution is needed, in order to contain $Q$ as well. Iutzeler and Mazoyer \cite[Theorem~9]{IM} obtain in this way a guarantee on the risk of prediction sets, which remains valid if the same data are used for training and calibration \cite[Section~3.5]{IM}. In this paper the ball has a different center and a different purpose. It is centered at the unknown law $P$, rather than at the empirical distribution, and it contains the laws $Q$ that the future observations may follow. Its size $\mu$ measures only the change from $P$ to $Q$, whereas the sampling error is accounted for separately, by the confidence band for $F_{x_N}$.

The works that are closest to ours use the inequality $Q\{z:f(x_N,z)>0\}\le F_{x_N}(R)+\mu/R$ that we derived in \cref{sec:contrib}, where $R>0$ is a distance from a violation, not to be confused with the size $\mu$ of the ball. This inequality is used by Yan et al.\ \cite{YPB} for chance constraints when the law of the observations varies over time, by Pantazis and Chong \cite{PC} for the estimation of reachable sets of dynamical systems, and by Campi et al.\ \cite{adv,OOD}, who combine it with a confidence bound on $F_{x_N}(R)$ for a prescribed $R$. As $R$ increases, the term $\mu/R$ decreases, whereas $F_{x_N}(R)$ may increase, and it is therefore desirable to select $R$ on the basis of the data. This is possible over a finite list of values. If the bound at each of $h$ prescribed values of $R$ has confidence $1-\beta$, then, by the union bound, all of them hold together with confidence at least $1-h\beta$, and the smallest one can be selected (see \cite[eq.~(19)]{adv} and \cite[eq.~(6)]{OOD}). The search over a continuum of values is left open in \cite[Section~IV]{OOD}. Our band holds for all the values of $R$ at once with confidence $1-\beta$, and it thus answers this question. Moreover, the bound of \cref{th:robust} uses all these values together, rather than the best one of them.

All the radii can be considered together since the decision $x_N$ is the same for all of them, so that an observation within distance $t$ of a violation is also within any larger distance of it. This need not be true if the decision changes with the radius, as in the work of Pantazis et al.\ \cite[Algorithm~1]{VESS} on virtual energy storage, where a robust program is solved for each value of $R$ in a finite grid and the solution with the smallest bound is selected. \Cref{th:band} does not apply directly to this case.

If the law $P$ is known, the worst-case probability of a violation over a Wasserstein ball centered at $P$ can be computed exactly. By optimal transport duality \cite{BM,GK}, it depends only on the distribution, under $P$, of the distance of an observation from the set of violations. In words, the worst case is obtained by moving the values of $z$ that are closest to the set of violations into this set, until the budget is used up, and it may only be approached if there are no nearest violations. When $P$ is an empirical distribution, Chen et al.\ \cite[Theorem~1]{CKW} compute this probability by sorting the distances of the observations from the set of violations and adding them up, starting from the smallest. For a general law, Ho-Nguyen and Wright \cite[Lemma~2.5]{HW} relate the worst-case probability of misclassification to the average of the smallest distances from misclassification. For changes of law measured by the L\'evy--Prokhorov distance, Aolaritei et al.\ \cite{ACP} reduce the problem to a one-dimensional one, for the law of a scalar score. In our problem the law $P$ is unknown, and the distribution of the distance from a violation must be inferred from the same observations that determined the decision. We bound it by means of the confidence band, and we then derive the smallest bound on the worst-case probability that the band implies.

\subsection{Organization and notation}
The paper is organized as follows. In \cref{sec:setup} we introduce decision rules, nested families of tests and the count $K_N(t)$. \Cref{sec:curves} contains the simultaneous confidence bounds, together with their sharp form for ordered rules. In \cref{sec:transfer} we show that the simultaneous guarantee reduces to a statement about one sample compression, and we use this fact to prove the validity of the band. \Cref{sec:transport} deals with changes of the sampling law, and it contains the main result (\cref{th:robust}). In \cref{sec:example} we illustrate the results on the delivery problem, and we examine how the bounds behave over repeated samples of increasing size on a blending problem. Conclusions are drawn in \cref{sec:end}. The longer proofs are given in the appendices, for better readability.

A \emph{list} is a finite sequence $T=(z_1,\ldots,z_n)$ of observations, in which repetitions are allowed and the order may matter. We put $[n]=\{1,\ldots,n\}$ and denote by $T_I$ the sublist indexed by $I\subseteq[n]$, in its original order. A \emph{sample} $S_n=(Z_1,\ldots,Z_n)$ is a random list of independent observations with common law $P$, and $\PP$ denotes probabilities over the sample. We write $a_+=\max\{a,0\}$, and $|I|$ for the number of elements of a set $I$. The indicator of an event is denoted by $\ind$.

\section{Decision rules and nested tests}\label{sec:setup}
In this section we introduce the decision rules under study, the tests against which their decisions are assessed, and the number of observations that needs to be counted for each test. In the simplest case, this number is that of the observations failing the test, increased by the constraints that are needed in addition to reproduce the solution.

\subsection{Decisions, risk and boundaries}\label{sec:nominal}
We next recall the terminology of \cite[Section~2]{D}. Let $(\cZ,\mathcal A)$ be the observation space.

\begin{definition}[Decision rule and risk]\label{def:decision}
A \emph{decision} $x$ is an element of a set $X$. With each $x$ we associate an \emph{acceptance set} $A(x)\in\mathcal A$. The decision \emph{accepts} $z$ if $z\in A(x)$ and \emph{rejects} it otherwise. We call $\Fail(x)=\cZ\setminus A(x)$ the \emph{failure set}. A \emph{decision rule} assigns a decision $x(T)$ to every list $T$, including the empty list. We put
\[
 \Gamma(T)=A(x(T)),\qquad V(T)=P\{\cZ\setminus\Gamma(T)\},
 \qquad x_n=x(S_n),\quad V_n=V(S_n).
\markhere\]
\end{definition}
In words, the \emph{nominal risk} $V_n$ is the conditional probability, given the sample, of rejecting a new independent observation of law $P$. For a scenario program, a failure is a violation of the constraint. When we consider a sublist $T_I$ we keep the indices, in order to distinguish equal observations at different positions. The rule, however, sees only the sublist, without the original indices.

\begin{definition}[Success and boundaries]\label{def:boundary}
Let $T=(z_1,\ldots,z_n)$ be a list. A set $I\subseteq[n]$ is \emph{successful} in $T$ if $x(T_I)$ accepts all the observations left out. We write
\[
 \cW(T)=\{I\subseteq[n]: z_i\in\Gamma(T_I)\ \text{for every }i\in[n]\setminus I\}.
\]
A \emph{boundary} is an inclusion-minimal member of $\cW(T)$. We denote the family of boundaries by $\cB(T)$ and call $s(T)=\min_{B\in\cB(T)}|B|$ the \emph{support complexity}. We write $s_n=s(S_n)$.
\end{definition}

A boundary should not be confused with a \emph{support}, that is, an inclusion-minimal set $I$ such that $x(T_I)=x(T)$. A support is required to reproduce the decision, whereas a boundary is only required to give a decision that accepts all the omitted observations. In the delivery problem, for instance, a support consists of just enough days to determine the number of vans on each route. The following two properties of a decision rule will be used in the sequel.

\begin{definition}[Projectivity and consistency]\label{def:proj}
A rule is \emph{projective} if, on every list, every superset of a successful set is successful and
\[
 I\in\cW(T)\quad\Longrightarrow\quad
 \cB(T_I)=\{B\in\cB(T):B\subseteq I\}.
\]
A rule is \emph{consistent} if the decision is invariant under permutations and, on every list,
\[
             I\in\cW(T)\quad\Longleftrightarrow\quad x(T_I)=x(T).
\markhere\]
\end{definition}

Under consistency, the boundaries are the supports \cite[Assumption~1 and Definition~2]{OOD}. Moreover, consistency implies projectivity \cite[Section~2.3]{D}. The main example is that of scenario programs. Let $X_0\subseteq X$ be the set of decisions allowed before any observation is made, put $X_z=\{x\in X:z\in A(x)\}$, and suppose that we choose the most preferred member of
\begin{equation}\label{eq:ordered}
                         X_0\cap\bigcap_{i=1}^n X_{z_i}
\end{equation}
in a fixed strict total order, assuming that such a choice exists for every list. If the decision on a sublist satisfies the omitted constraints, then it remains the most preferred feasible decision when these constraints are put back. Conversely, the decision on the full list satisfies all the constraints. Hence the rule is consistent, also when the sets $X_z$ are discrete or nonconvex.

For the perturbations considered in the introduction, all we need to know about a decision is which observations it accepts. The following lemma, given in \cite[Section~2.4]{D}, states that this information is preserved by every successful sublist. We include the short proof, since the lemma will be used at points that may have probability zero under $P$.

\begin{lemma}[Preservation of the acceptance set]\label{lem:pointwise}
Let the rule be projective on every finite list. Then, $\Gamma(T_I)=\Gamma(T)$ for every finite list $T$ and every set $I$ that is successful in $T$.
\end{lemma}

\begin{proof}
We append an arbitrary $z$ to $T$. If the decision on $T$ accepts $z$, then the old list is successful in the enlarged list, so that its boundaries persist. Since $I$ contains one of them, the decision on $T_I$ accepts $z$. Conversely, if the decision on $T_I$ accepts $z$, then $I$ is successful in the enlarged list, and so is its superset $[n]$, which concludes the proof. \EoP

If projectivity holds only almost surely, at each sample size, then the same argument yields, for almost every sample, equality up to a set of $P$-measure zero. Such a set, however, may acquire positive probability under a change of law, as we shall see in \cref{rem:pointwise}.

\subsection{Nested families of tests}\label{sec:tests}
A test specifies when a given observation $z$ is to count as a failure for a decision $x$, and an observation that is accepted by $x$ may well fail a more demanding test. This allows us to ask different questions about the same decision.

\begin{definition}[Nested family of tests]\label{def:tests}
Let $\mathcal I$ be a nonempty real interval, whose elements we call \emph{levels}. For each decision $x$ and each $t\in\mathcal I$, let $E_t(x)$ be the set of observations that fail the test at level $t$. The family of tests is \emph{nested} if, for each $x$,
\[
       s\le t \quad\Longrightarrow\quad E_s(x)\subseteq E_t(x),
             \qquad s,t\in\mathcal I .
\]
We write $F_x(t)=P(E_t(x))$, and $x\sim x'$ if $E_t(x)=E_t(x')$ for all $t$.
\end{definition}
The family is prescribed before sampling, but any of its members may be chosen afterwards. In the delivery problem, for instance, we may vary the total number of extra orders allowed on the two routes. Testing for an increase on the first route alone and then on the second route alone would in general give two failure sets neither of which contains the other. Two families of tests are of special interest.

\emph{Perturbations.} Suppose that $\cZ$ is a metric space with distance $d$. An observation fails at radius $t\ge0$ if a change of size at most $t$ can turn it into a rejection \cite{adv,OOD}, that is,
\begin{equation}\label{eq:balls}
 E_t(x)=\{z:\text{there exists }y\in\Fail(x)\text{ with }d(z,y)\le t\}.
\end{equation}
In particular, $E_0(x)=\Fail(x)$.

\emph{Losses.} Let $\ell(x,z)$ be a cost incurred under the decision $x$, such as the cost of using an outside carrier for the orders left over. Each cost limit $b$ gives a test, with failure if $\ell(x,z)>b$. Since the test becomes more demanding as the limit is lowered, we use $t=-b$ in order to have increasing failure sets. In this case $F_x(-b)=P\{\ell(x,Z)>b\}$, and a bound on these probabilities for all $b$ provides information on the entire distribution of the cost at the computed decision \cite[Section~V]{post}. With an independent sample for the evaluation one may use the order statistics of the losses \cite{Snell}. Here, the same observations serve for both design and evaluation.

\subsection{Determining sets and the observation count}
For the perturbation tests, two decisions with the same acceptance set give the same tests. Hence, by \cref{lem:pointwise}, any boundary of a projective rule suffices to reproduce the tests. For a cost, instead, two decisions may accept the same observations and have different costs on them. We therefore need to specify what the selected observations must reproduce.

\begin{definition}[Determining sets]\label{def:det}
To each list $T$ of length $n$ we associate a nonempty family $\cD(T)$ of subsets of $[n]$, called \emph{determining sets}. We require that for every $A\in\cD(T)$,
\begin{equation}\label{eq:trace}
 A\subseteq I\subseteq[n]\quad\Longrightarrow\quad
 x(T_I)\sim x(T),\qquad \cD(T_I)=\{B\in\cD(T):B\subseteq I\}.
\end{equation}\markbelow
\end{definition}
In words, if a sublist contains a determining set, possibly together with other observations, then the failure sets of all the tests are unchanged, and the determining sets still available are those contained in the sublist. We call \eqref{eq:trace} the \emph{trace property}, and we observe that it continues to hold if we only keep the minimal determining sets.

For a projective rule we may take $\cD(T)=\cB(T)$ whenever the tests depend on $x$ only through $A(x)$. For a consistent rule, the same choice works for \emph{any} nested family, since every successful sublist reproduces the decision. In the delivery problem, and in scenario programs in general, we can thus use the supports of the solution for both kinds of tests.

We are now ready to define the count on which our bounds are based. Let $J_t(T)$ be the set of indices of the observations that fail the test at level $t$, which we call the \emph{marked} observations, and put
\begin{equation}\label{eq:count}
 \begin{split}
 J_t(T)&=\{i:z_i\in E_t(x(T))\},\\
 K(T,t)&=\min_{A\in\cD(T)}|A\cup J_t(T)|
        =|J_t(T)|+\min_{A\in\cD(T)}|A\setminus J_t(T)|.
 \end{split}
\end{equation}
The last minimum counts the observations needed in addition to those already marked. Notice that the best determining set may change with $t$, as we shall see in \cref{sec:reading}. If the minimum is difficult to compute, then the use of $|A\cup J_t(T)|$ for any $A\in\cD(T)$ yields a conservative upper band. For the lower band in \cref{th:two}, instead, we use the exact count, since increasing it may invalidate the bound.

We write $K_n(t)=K(S_n,t)$ and observe that both $K_n(t)$ and $F_{x_n}(t)$ are nondecreasing in $t$. For the perturbation tests, $F_{x_N}(0)=V_N$. Moreover, if the rule is projective and $\cD=\cB$, then $K_N(0)=s_N$. Indeed, every boundary gives the same acceptance set as the full sample and accepts every omitted observation, so that each rejected observation belongs to every boundary. At $t=0$ we therefore recover the two quantities that are related in \cite[Theorem~1]{D}.

\emph{Standing conventions.} We allow the order of arrival to matter, and we call a rule \emph{symmetric} if permuting the list does not change the decision and permutes the determining sets accordingly. The observation and decision spaces are standard Borel spaces, and we assume the Borel measurability of the maps and of the membership indicators used below. In particular, test membership is jointly Borel in $(x,t,z)$. For \eqref{eq:balls} this is an assumption on the dilated failure sets as well as on the original one, which holds, for instance, on a countable observation space with Borel membership in $\Fail(x)$. All probability measures are understood to be completed, i.e., every subset of an event of probability zero is assigned probability zero. This guarantees, in particular, that events defined through the existence of a law $Q$ or of a budget $\mu$ have a well-defined probability (see Appendix~\ref{ap:shift}).

\section{Simultaneous risk bounds}\label{sec:curves}
By \cref{th:robust}(a), which we prove in \cref{sec:tight}, the worst-case risk under a change of law depends on the averages of $F_{x_N}$ over the intervals $(0,R)$, where the best value of $R$ depends on the budget and on the unknown function $F_{x_N}$ itself. A bound on $F_{x_N}$ at one prescribed radius is sufficient for the bound of \cite{OOD}, but not for estimating these averages, nor for choosing $R$ from the sample. For this purpose we need a bound that holds at all the radii at once. \Cref{th:band} below provides such a bound, i.e., the band $G$, with the same confidence that is available for a single radius. The bound on the worst-case risk in part (c) of the same theorem is then obtained by replacing $F_{x_N}$ with $G$. Any other valid band can be used in this step, and a smaller band gives a smaller bound. For this reason, we also discuss the choice of the confidence curve from which the band is computed. \Cref{th:affine} gives a simple alternative, and \cref{th:ordered} characterizes all the valid curves for ordered rules. The results of this section hold for any nested family of tests, and perturbations are the case of interest for \cref{th:robust}.

\subsection{Confidence curves and their guarantee}
Let the sample size $N\ge1$ and $0<\beta<1$ be fixed. A \emph{confidence curve} is a list of numbers
\[
                      0\le u_0\le u_1\le\cdots\le u_N=1 ,
\]
where $u_j$ is the risk bound that we report whenever $K_N(t)=j$. The entry one at $j=N$ means that no information is given at this count. We say that the curve is \emph{calibrated at confidence $1-\beta$} for a class of problems if, for each problem in that class,
\begin{equation}\label{eq:band}
 \PP\{F_{x_N}(t)\le G(t)\ \text{for all }t\in\mathcal I\}\ge 1-\beta,
                    \qquad G(t)=u_{K_N(t)} .
\end{equation}

A few words help clarify this statement, in which there are two sources of randomness. Once the sample is given, $F_{x_N}(t)$ is the probability that a fresh observation fails the test, whereas the outer probability $\PP$ refers to the sample from which both $x_N$ and $G$ are computed. A single underestimate, wherever it occurs along the family, counts as an error for that sample. It follows that, on every sample for which the inequalities in \eqref{eq:band} hold, any $t$ chosen subject to $G(t)\le\alpha$ satisfies $F_{x_N}(t)\le\alpha$, and even the tolerated risk $\alpha$ may be selected upon seeing the band. The decision rule, the family of tests and the curve $u$ must instead be specified in advance. Choosing the most favorable of several curves after looking at the data would require its own justification.

\begin{remark}[The role of nesting]
Nesting is essential for a guarantee of this kind. To see this, take a fixed decision, and let the observations consist of $h$ independent Bernoulli coordinates, each equal to one with probability $p$. Let test $i$ declare a failure when coordinate $i$ equals one, and suppose that we report the bound $\varepsilon$, with $0\le\varepsilon<p<1$, if no failure was observed for a test, and one otherwise. The probability of an erroneous report is $(1-p)^N$ for each test, but it is $1-[1-(1-p)^N]^h$ for the whole family, and the latter tends to one as $h$ increases. Hence, even for a fixed decision, the probability of error may be large when we search among unrelated tests.
\end{remark}

\subsection{A distribution-free confidence band}
Given $\beta\in(0,1)$, we consider the curve of Garatti and Campi \cite[eqs.~(5)--(6)]{GC}, which is also used in \cite[eq.~(3)]{OOD} for a prescribed radius. For each $j<N$, let $q_j\in(0,1)$ be the solution of
\begin{equation}\label{eq:GC}
   \binom Nj q_j^{N-j}=\frac{\beta}{N}\sum_{m=j}^{N-1}\binom mj q_j^{m-j},
       \qquad u_j=1-q_j,\qquad u_N=1 .
\end{equation}
The curve depends only on $N$ and $\beta$, and it can be computed once and for all by solving these $N$ scalar equations one at a time, by bisection. Indeed, after division by the left-hand side, the right-hand side decreases strictly from infinity to a value below one as $q_j$ goes from zero to one. At a fixed argument the ratio decreases with $j$, by inspection of the binomial coefficients, hence the $u_j$ are nondecreasing. The following theorem holds.

\begin{theorem}[Simultaneous confidence band]\label{th:band}
Let $N\ge1$ and $0<\beta<1$, let the family of tests be nested, and let the determining sets of the decision rule satisfy \eqref{eq:trace}. Then, the curve \eqref{eq:GC} satisfies \eqref{eq:band} for every sampling law, also when the decision rule uses the order of arrival. Equality in \eqref{eq:band} is attained, for a constant decision and a suitable nested family of tests.
\end{theorem}
\Cref{th:band} states that the curve used for one prescribed radius suffices for the whole family of tests, at the same confidence level. For a single preferent compression (see \cref{sec:compression}), the fact that this level cannot be improved was proved by Paccagnan and Tirlea \cite[Theorem~4]{PT}. For the losses of \cref{sec:tests}, for instance, we have that, with confidence at least $1-\beta$, the probability that the cost does not exceed $b$ is at least $1-G(-b)$, for every cost limit $b$ at once. The proof of \cref{th:band} is given in \cref{sec:calibration}, as an application of the reduction to one compression.

\subsection{A common margin for all tests}
A particularly simple alternative to \eqref{eq:GC} consists in reporting $K_N(t)/N$ plus the same margin at every $t$, truncated at one. Garatti and Campi \cite{GC26} give a margin of order $N^{-1/2}$ for a related count, which involves a selected compression and the errors on the training sample. We next determine the least admissible margin for each $N$.

Let $U_{(1)}<\cdots<U_{(N)}$ be the order statistics of $N$ independent uniform random variables on $(0,1)$, and put
\begin{equation}\label{eq:H}
                 H_N(u)=\PP\{\exists\,j<N:U_{(j+1)}>u_j\}.
\end{equation}
This quantity has a simple interpretation. Consider a constant decision, with the empty set as determining set, and let $E_t=(0,t)$, for $0\le t\le1$, under the uniform law on $(0,1)$. The count is then the number of observations below $t$, and the largest $t$ at which this count equals $j<N$ is $U_{(j+1)}$. Thus $H_N(u)$ is the probability of an error somewhere in this band. For a score fixed independently of the observations, the order-statistic condition used by Bates et al.\ \cite{BCLRS} to bound the false positive rate at all thresholds reads $H_N(u)\le\beta$ in our notation, with their $b_{j+1}=u_j$. The next two theorems give settings in which this condition remains necessary and sufficient when the decision is computed from the same sample, provided that the count is adjusted as in \eqref{eq:count}.

\begin{theorem}[A common additive margin]\label{th:affine}
Consider the confidence curve $u_j=\min\{1,a+bj\}$, $j=0,\ldots,N$, where $0\le a<1$, $b>0$ and $a+bN\ge1$. Then, the worst probability of error in \eqref{eq:band}, over all sampling laws and all rules and nested families satisfying \eqref{eq:trace}, is the number $H_N(u)$ in \eqref{eq:H}. In particular, for $b=1/N$,
\begin{equation}\label{eq:KS}
 \sup\PP\!\left\{\exists\,t:F_{x_N}(t)-\frac{K_N(t)}{N}>a\right\}
      =\PP\!\left\{\max_{1\le i\le N}\left(U_{(i)}-\frac{i-1}{N}\right)>a\right\}.
\end{equation}
\end{theorem}
The proof of \cref{th:affine} is given in Appendix~\ref{ap:affine}. The statistic on the right of \eqref{eq:KS} is the largest shortfall of the empirical distribution function of the uniforms below their common distribution function, whose law is the one-sided Kolmogorov--Smirnov law \cite{BT}. Its $(1-\beta)$-quantile is therefore the smallest common margin. For the nominal risk of ordered rules the same law was obtained in \cite[eq.~(15)]{D}. The margin holds here for all the tests simultaneously, and no ranking of the decisions is required.

\begin{remark}[Choosing between the two curves]
By Massart's inequality \cite{Mas}, the smallest common margin is at most $\sqrt{\log(1/\beta)/(2N)}$ for $\beta\le1/2$. For $N=200$ and $\beta=0.05$, for instance, this expression is equal to $0.0865$, while the exact quantile is $0.0857$. For the same $N$ and $\beta$, the common margin gives the smaller bound at the intermediate counts, i.e., for $33\le j\le156$, while the curve \eqref{eq:GC} is preferable at all the other counts $j<N$. For instance, the latter gives $u_8\simeq 9.14\%$ and $u_{40}\simeq29.20\%$, and the former gives $12.57\%$ and $28.57\%$, respectively. The choice between the two has to be made before looking at the data.
\end{remark}

\subsection{The sharp bound for ordered decision rules}\label{sec:order}
The bounds of \cref{sec:transport} on the risk under a change of law can be computed from any valid confidence curve, and we next ask which curves are valid. For a large class of decision rules, the uniform experiment in \eqref{eq:H} provides the sharp answer for \emph{every} curve. Consider a fixed list $T$, and suppose first that the decision is obtained from \eqref{eq:ordered}. We may then rank the sublists of $T$ according to their solutions, with the most preferred solution first. Adding constraints can only increase the rank or leave it unchanged, and the rank stays the same if and only if none of the added constraints excludes the current solution. We next isolate this property, following \cite[Definition~5]{D}.

\begin{definition}[Ordered rule]\label{def:ordered}
A rule with determining sets satisfying \eqref{eq:trace} is \emph{ordered} if, on every finite list $T$ of length $h$, we can assign to the subsets $I$ of $[h]$ values $w(I)$ in a totally ordered set such that, for $I\subseteq J\subseteq[h]$,
\begin{equation}\label{eq:rank}
 w(I)\le w(J),\qquad
 w(I)=w(J)\quad\Longleftrightarrow\quad A\subseteq I\ \text{for some }A\in\cD(T_J).
\end{equation}\markbelow
\end{definition}
In words, enlarging a sublist leaves the rank unchanged precisely when the smaller sublist already contains a determining set of the larger one, in which case \eqref{eq:trace} ensures that the tests do not change. Notice that the ranking concerns the sublists, and that it is distinct from the order of arrival of the observations. If $\cD=\cB$ and the rule is projective, then the last condition in \eqref{eq:rank} says that $I$ is successful in $T_J$, and we recover the ordered rules of \cite{D}. In this case, the rank has the monotonicity and locality properties of an LP-type problem \cite{MSW,GMRS}. Conversely, consider a projective rule on a finite list, and call violators of $I$ the indices $\ell\notin I$ for which $z_\ell\notin\Gamma(T_I)$. If the violator space thus defined is acyclic, as is the case for LP-type problems, then the rule admits such a ranking \cite[Proposition~14]{GMRS}; see also \cite[Section~2.5]{D}. The tests, on the other hand, may be unrelated to the constraints used in making the decision.

\begin{theorem}[Ordered decision rules]\label{th:ordered}
For every confidence curve $u$, taking the supremum over all the ordered rules in the sense of \cref{def:ordered}, all nested families of tests and all sampling laws, we have, with $H_N(u)$ as in \eqref{eq:H},
\begin{equation}\label{eq:ord}
         \sup\PP\{\exists\, t:F_{x_N}(t)>u_{K_N(t)}\}=H_N(u).
\end{equation}
In particular, for $0\le k<N$ and $0<\varepsilon<1$,
\begin{equation}\label{eq:binomial}
 \boxed{\ \sup\PP\{\exists\,t: K_N(t)\le k,\ F_{x_N}(t)>\varepsilon\}
       =\sum_{j=0}^{k}\binom Nj\varepsilon^j(1-\varepsilon)^{N-j}.\ }
\end{equation}
\end{theorem}
\Cref{eq:binomial} follows from \eqref{eq:ord} by setting $u_j=\varepsilon$ up to $k$ and $u_j=1$ thereafter. The event in \eqref{eq:H} is then $U_{(k+1)}>\varepsilon$, i.e., at most $k$ uniforms fall in $(0,\varepsilon]$. If the rule is projective, $\cD=\cB$ and we only consider the test at radius zero, then the count is $s_N$ and we recover the nominal result of \cite[Theorem~1]{D}. The theorem states that the same number bounds the probability of finding \emph{any} test, among those in the family, with count at most $k$ and risk greater than $\varepsilon$.

The proof of \cref{th:ordered} is given in Appendix~\ref{ap:ordered}, and it extends the interpolation argument of \cite[Appendix~A.2]{D}. The additional difficulty is that the test witnessing an error may differ from one sample to the next. We remark that the probability in \eqref{eq:binomial} refers to the joint event of finding a sufficiently small count and underestimating the risk at that test. A bound on the risk conditional on the observed count is a different matter, which we do not address here.

\section{Reduction to one sample compression}\label{sec:transfer}
In this section we show that all the tests can be examined at the confidence level of a single one, and we use this fact to prove \cref{th:band}, on which the main result relies. The difficulty is that the test at which the band underestimates the risk depends on the sample. We overcome it by associating with all the tests together a single selection, or compression, of the sample, and by bounding the probability of error for the latter.

\subsection{Preferent and stable compressions}\label{sec:compression}
A rule for selecting a subcollection of a sample is called a \emph{compression}. For example, on a list of distinct numbers one can select the largest. Deleting any of the other numbers leaves the selection unchanged, whereas a new observation changes it if it exceeds the current maximum. The probability of a change in the selection is the object studied in \cite{CG23,PT}.

Suppose first that the rule is symmetric. We can then regard a sample as a multiset, that is, a set with multiplicities, and we use $\uplus$ for multiset addition. A compression $c$ selects a submultiset $c(T)$ of $T$. Following Paccagnan and Tirlea \cite[Definition~2]{PT}, we call it \emph{preferent} if, counting multiplicities,
\begin{equation}\label{eq:pref}
         c(T)\subseteq I\subseteq T\quad\Longrightarrow\quad c(I)=c(T).
\end{equation}
In words, the selection stays the same if we delete any of the observations that were not selected. This is the deletion form of the preference property of Campi and Garatti \cite[Lemma~3]{CG23}. For the related stability condition on the reconstructed classifier, see Hanneke and Kontorovich \cite[Definition~8]{HK}. Suppose now that we add a fresh observation to the compressed sample and compute the compression again. The probability that the selection changes is
\begin{equation}\label{eq:phi}
              \phi_c(T)=P\{z:c(c(T)\uplus\{z\})\ne c(T)\}.
\end{equation}
We remark that the fresh observation is here added to the \emph{compressed} sample. Adding $z$ to the full sample would describe a different experiment, under \eqref{eq:pref} alone.

We next consider the case in which the order of arrival matters. A compression $d$ now selects positions $W(T)$ and returns the list $d(T)=T_{W(T)}$. We require that, whenever $W(T)\subseteq I\subseteq[n]$, the positions selected on $T_I$ correspond exactly to $W(T)$, and we call this a \emph{stable selection of positions}. If we delete one unselected observation, then there is at least one position at which it can be put back into the compressed list without changing the selection, namely, its original position relative to the selected observations. Accordingly, let $M\oplus_r z$ denote the insertion of $z$ after the first $r$ entries of $M$, including insertion at the beginning for $r=0$, and, with $M=d(T)$, put
\[
 \phir_d(T)=P\{z:d(M\oplus_r z)\ne M\ \text{for every }0\le r\le |M|\}.
\]
Here, we compare the returned lists, including multiplicities and order, and the arrow refers to the order of arrival.

\subsection{The transfer principle}
Fix $N\ge1$ and a curve $0\le u_0\le\cdots\le u_N=1$ chosen independently of the data. For a given $P$ put
\begin{align}
 \cA_N(P,u)&=\sup_{x,\cD,E}\PP\{\exists\,t\in\mathcal I:
                         F_{x_N}(t)>u_{K_N(t)}\},\label{eq:A}\\
 \cC_N(P,u)&=\sup_c\PP\{\phi_c(S_N)>u_{|c(S_N)|}\}.\label{eq:C}
\end{align}
The suprema range over symmetric rules with their determining sets and nested tests, and over preferent multiset compressions, respectively. In words, $\cA_N(P,u)$ is the worst probability that the bound fails for \emph{some} test of a family, whereas $\cC_N(P,u)$ is the worst probability that it fails for one compression. We write $\Ar_N(P,u)$ for \eqref{eq:A} with all rules satisfying \eqref{eq:trace}, and $\Cr_N(P,u)$ for \eqref{eq:C} with stable selections of positions and $\phir_d$ in place of $\phi_c$. The following theorem states that examining a whole family of tests does not entail a larger worst probability of error.

\begin{theorem}[Transfer principle]\label{th:transfer}
For every sampling law $P$, sample size $N\ge1$ and confidence curve $u$, the worst probabilities of error defined in \eqref{eq:A} and \eqref{eq:C}, and their counterparts for the rules that use the order of arrival, satisfy
\begin{equation}\label{eq:transfer}
 \boxed{\ \cA_N(P,u)=\cC_N(P,u),\qquad \Ar_N(P,u)=\Cr_N(P,u).\ }
\end{equation}
In either case, for each rule and nested family of tests satisfying \eqref{eq:trace}, and for each $\eta>0$, there is one compression $c_\eta$ of the corresponding kind such that, on every sample of size $N$,
\begin{equation}\label{eq:path}
 \{\exists\,t:F_{x_N}(t)>u_{K_N(t)}+\eta\}
 =\{|c_\eta(S_N)|<N\}
 =\{\phi_{c_\eta}(S_N)>u_{|c_\eta(S_N)|}\},
\end{equation}
where $\phi$ is replaced by $\phi^{\to}$ for lists. Moreover,
\[
 0\le \Cr_N(P,u)-\cC_N(P,u)\le\PP\{\exists\,1\le i<j<k\le N:\ Z_i=Z_k\ne Z_j\}.
\]
The two values coincide for atomless $P$, i.e., when $P\{z\}=0$ for every $z$. They also have the same supremum over all sampling laws and spaces.
\end{theorem}

The proof of \cref{th:transfer} is given in Appendix~\ref{ap:transfer}, and its main idea is the following. We search for an error starting with the smallest count, and we stop at the first count at which some test has a risk larger than the reported bound. We then select a determining set and the marks that witness this error. Since the tests are nested, all the marks that were needed at the earlier stages are among those selected, so that deleting the other observations cannot produce an earlier stop. The compression obtained in this way may use the unknown law $P$. This is not a limitation, since it only serves in the proof, and computing the band only requires the observed counts.

The identities in \eqref{eq:transfer} compare worst probabilities at the \emph{same} law $P$. For a law without atoms, equal observations have probability zero, and the order of arrival offers no advantage. For a law with atoms, instead, the theorem bounds the difference between the two values. In either case the worst probability over all laws is the same, and we write
\[
                \cC_N(u)=\sup_P\cC_N(P,u)=\sup_P\Cr_N(P,u).
\]

\subsection{Calibration by sample size and proof of Theorem~\ref{th:band}}\label{sec:calibration}
By \cref{th:transfer}, in order to prove \cref{th:band} we need only bound the probability of error for a single compression in the symmetric case, also for the rules that use the order of arrival. The uniform experiment in \eqref{eq:H} shows that $H_N(u)\le\cC_N(u)$. In order to obtain a matching upper bound, we consider the same compression on smaller samples, and we assign to each sample size $m<N$ a weight $w_m$, which represents its share of the allowed probability of error. Put $q_j=1-u_j$.

\begin{proposition}[Calibration by sample size]\label{pr:weights}
Let $u$ be a confidence curve and put $q_j=1-u_j$. Suppose that $w_0,\ldots,w_{N-1}$ are nonnegative and that for each $j<N$ with $q_j>0$,
\begin{equation}\label{eq:weights}
    \sum_{m=j}^{N-1}\binom mj q_j^{m-j}w_m
                          \ \ge\ \binom Nj q_j^{N-j}.
\end{equation}
Then $\cC_N(u)\le\sum_{m=0}^{N-1}w_m$. If all these inequalities are equalities and $w_m=0$ when $q_m=0$, then
\begin{equation}\label{eq:exact}
                    \cC_N(u)=H_N(u)=\sum_{m=0}^{N-1}w_m .
\end{equation}
\end{proposition}
For the curve \eqref{eq:GC}, the equalities in \eqref{eq:exact}, with common value $\beta$, are obtained in \cite[Section~IV-B]{PT}. In order to use \cref{pr:weights} for other curves, we set $w_m=0$ at the inactive indices, that is, those for which $q_m=0$. The remaining triangular system in \eqref{eq:weights} can then be solved backwards with equality. If its solution is nonnegative, a calculation involving only $N$ numbers yields the exact worst probability of error over the entire class.

\begin{proof}
By \cref{th:transfer} it suffices to consider one compression. We give the counting argument of Paccagnan and Tirlea \cite[Section~IV-A]{PT} in a form that exhibits the role of the weights. Let
\[
       p_{n,j}=\PP\{|c(S_n)|=j,\ \phi_c(S_n)>u_j\},
\]
and delete an index chosen uniformly and independently of the observations. On the event defining $p_{n,j}$, at least $n-j$ deletions do not affect the selection $M=c(S_n)$, counting positions even in case of ties. By \eqref{eq:pref}, adding the deleted observation to $M$ then does not change it either, and the remaining sample must satisfy the event defining $p_{n-1,j}$. Given such a remaining sample, the deleted observation is independent of it and leaves $M$ unchanged with probability at most $q_j$. By comparing the two probabilities we obtain, for $j<n$,
\[
           (1-j/n)p_{n,j}\le q_j p_{n-1,j},\qquad\text{whence}\qquad
           \frac{p_{N,j}}{\binom Nj}\le q_j^{N-m}\frac{p_{m,j}}{\binom mj}
                      \quad(j\le m\le N).
\]
We multiply \eqref{eq:weights} by $p_{N,j}/(\binom Nj q_j^{N-j})$ and sum over the active indices $j$, those for which $q_j>0$. The result is
\[
              \sum_{j<N}p_{N,j}\le\sum_{m<N}w_m\sum_{j=0}^m p_{m,j}
                                  \le\sum_{m<N}w_m ,
\]
which proves the first claim.

In order to see when this bound equals \eqref{eq:H}, let $h_m$ be the probability that $m$ fresh uniforms, in increasing order, satisfy the first $m$ comparisons $U_{(i)}\le u_{i-1}$, with $h_0=1$. Partitioning according to the first failed comparison, as in \cite[eq.~(14)]{D}, gives
\begin{equation}\label{eq:first}
             1=\sum_{j=0}^m\binom mj h_j q_j^{m-j},\qquad 0\le m\le N,
              \qquad 0^0=1 .
\end{equation}
Indeed, if the comparison $j+1$ is the first to fail, then the first $j$ observations in increasing order satisfy their comparisons and the remaining ones exceed $u_j$. At $m=N$ we subtract $h_N$ and use \eqref{eq:weights}, which holds with equality for the active indices. Interchanging the sums and applying \eqref{eq:first} once more, we obtain $1-h_N=\sum_{m<N}w_m$, which concludes the proof. \EoP

\begin{proof}[Proof of \cref{th:band}]
If we assign $w_m=\beta/N$ to every sample size $m=0,\ldots,N-1$, then \eqref{eq:weights} holds with equality by \eqref{eq:GC}. \Cref{pr:weights} therefore yields $\cC_N(u)=H_N(u)=\beta$. The claimed guarantee then follows from \cref{th:transfer}, and the constant decision in the uniform experiment attains equality. \EoP

\begin{remark}[When ordering matters]
The equality $\cC_N(u)=H_N(u)$ does not hold for all curves, hence the assumption of ordering cannot be dropped in \cref{th:ordered}. For $N=2$ and $u=(1/2,1/2,1)$, for instance, the supremum in \eqref{eq:ord} is $H_2(u)=3/4$ for ordered rules, but without ordering it is equal to one, already for the nominal test \cite[Proposition~2]{D}.
\end{remark}

\section{Robustness to distributional shift}\label{sec:transport}
We now consider the case in which the law of the observations changes after the decision has been computed. In the delivery problem, a day with orders $(14,22)$ can be turned into a day with a shortage by adding three orders on the second route, if the capacity is 24 orders on each route, while a day with 24 orders on that route needs only one more. Given a limited number of extra orders to be distributed over many days, more shortages can be caused by starting with the days that are closest to failure. The probabilities $F_{x_N}(t)$ tell us how many such days are available, as a fraction of all days, and they are bounded by the band of \cref{sec:curves}.

\subsection{The robust risk}\label{sec:robustrisk}
Let $\cZ$ be a complete separable metric space with distance $d$ and its Borel $\sigma$-algebra. We write $Z$ for an observation with the sampling law $P$, and $Y$ for the observation after a change to a law $Q$. The first Wasserstein distance
\[
              W_1(P,Q)=\inf\{\EE\,d(Z,Y):Z\sim P,\ Y\sim Q\}
\]
is the least average displacement, where the infimum is over all joint distributions of $(Z,Y)$ with these marginals, called couplings. We consider laws with finite first moment. For a given budget $\mu\ge0$, the \emph{robust risk} is
\begin{equation}\label{eq:true}
                 \risk_{P,x}(\mu)=\sup_{Q:W_1(P,Q)\le\mu}Q(\Fail(x)).
\end{equation}
Thus the ball is centered at the unknown sampling law $P$, and the new law $Q$ is allowed to depend on the computed decision. At $\mu=0$ the robust risk reduces to the nominal one.

It is worth highlighting the distinction between the budget $\mu$ and the test radius $t$. A test at radius one asks whether a change of at most one order can cause a shortage on a given day. A budget of one order per day allows, for instance, a change of ten orders on a tenth of the days and no change on the others.

In the transport problem the relevant quantity is the distance from an observation to the failure set \cite{BM,CKW}. For classification, Yam and Lau \cite{YL} also use distances to misclassification, under models that allow both movement and reweighting of probability mass. We put $D_x(z)=\inf_{y\in\Fail(x)}d(z,y)$, with value $+\infty$ for an empty failure set, and we use the tests \eqref{eq:balls}, so that
\[
             \{D_x<t\}\subseteq E_t(x)\subseteq\{D_x\le t\}.
\]
An observation at distance exactly $t$ from the failure set belongs to $E_t(x)$ if and only if it has a nearest failure. For a consistent rule with $\cD=\cB$, the count $K_N(t)$ is the ball-complexity of Campi et al.\ \cite[Definition~4]{OOD}.

\subsection{From one radius to the whole band: a tight bound}\label{sec:tight}
Knowing only the nominal risk gives little information about the effect of a change of law. If $P$ puts all its mass at a point at distance $a>0$ from the failure set, then the nominal risk is zero, but the robust risk is one as soon as $\mu>a$. In order to account for the distances from the failure set, for $\mu>0$ and a nondecreasing function $H:[0,\infty)\to[0,1]$ we put
\begin{equation}\label{eq:Lambda}
  \Lambda_\mu(H)=\min\left\{1,\inf_{R>0}\left(\frac1R\int_0^R H(t)\,dt+\frac{\mu}{R}\right)\right\}.
\end{equation}
If $H$ tends to one at infinity, the expression to be minimized tends to infinity as $R$ decreases to zero, and to one as $R$ tends to infinity. Hence, its infimum is attained whenever it is below one. It follows that, for such an $H$ and for $0<\alpha<1$,
\begin{equation}\label{eq:inverse}
    \Lambda_\mu(H)\le\alpha
    \quad\Longleftrightarrow\quad
    \mu\le\max_{R\ge0}\int_0^R\bigl(\alpha-H(t)\bigr)\,dt=\int_0^\infty\bigl(\alpha-H(t)\bigr)_+\,dt ,
\end{equation}
where the equality holds since $H$ is nondecreasing.

Recall that the band $G(t)=u_{K_N(t)}$ is a nondecreasing step function with finitely many steps. If $\Fail(x_N)$ is empty, we set the following two bounds equal to zero for all budgets. Otherwise, $G(t)$ eventually equals one, and at $\mu>0$ we put
\begin{align}
  \Rh(\mu)&=\Lambda_\mu(G),\label{eq:integrated}\\
  \Rb(\mu)&=\min\left\{1,\inf_{R>0}\left(G(R)+\frac{\mu}{R}\right)\right\},
                                                           \label{eq:plain}
\end{align}
with $\Rh(0)=\Rb(0)=G(0)$. We call $\Rh$ the \emph{integrated} bound, while $\Rb$ is the best \emph{single-radius} bound.

\begin{theorem}[Main result: tight risk bound under a change of law]\label{th:robust}
Let $\cZ$ be a complete separable metric space, let $P$ have finite first moment, and consider the perturbation tests \eqref{eq:balls}, the robust risk \eqref{eq:true} and the function $\Lambda_\mu$ in \eqref{eq:Lambda}. In parts (a) and (b), let $x$ be a decision with $\Fail(x)\ne\varnothing$. In parts (c) and (d), let $x_N$ be the decision computed from the sample, let the determining sets satisfy \eqref{eq:trace}, let the confidence curve $u$ be fixed before sampling, and let $G(t)=u_{K_N(t)}$ be the resulting band, with the bounds $\Rh$ and $\Rb$ in \eqref{eq:integrated} and \eqref{eq:plain}.
\begin{enumerate}
\item[(a)] \emph{Exact value.} For every $\mu>0$ we have $\risk_{P,x}(\mu)=\Lambda_\mu(F_x)$. If every $z\in\cZ$ has a nearest failure, i.e., if the infimum defining $D_x(z)$ is attained, then there is a law $Q^*$ with $W_1(P,Q^*)\le\mu$ and $Q^*(\Fail(x))=\risk_{P,x}(\mu)$.
\item[(b)] \emph{The single-radius bound is not attained.} If $\mu,R>0$ and $F_x(R)+\mu/R<1$, then $Q(\Fail(x))<F_x(R)+\mu/R$ for every law $Q$ with $W_1(P,Q)\le\mu$.
\item[(c)] \emph{Bound computed from the data.} With probability at least $1-\cC_N(P,u)$ for symmetric rules, and at least $1-\Cr_N(P,u)$ for rules using the order of arrival,
\begin{equation}\label{eq:robust}
       \risk_{P,x_N}(\mu)\le\Rh(\mu)\le\Rb(\mu)
                       \qquad\text{for every }\mu\ge0 .
\end{equation}
For the curve \eqref{eq:GC} this probability is at least $1-\beta$.
\item[(d)] \emph{Optimality given the band.} For each sample with $\Fail(x_N)\ne\varnothing$ there is a finitely supported law $P^\circ$ on $\cZ$ such that $P^\circ(E_t(x_N))=G(t)$ for all $t\ge0$ and $\risk_{P^\circ,x_N}(\mu)=\Rh(\mu)$ for all $\mu\ge0$.
\end{enumerate}
\end{theorem}
\Cref{th:robust} can be compared with the result of Campi et al.\ under their own hypotheses, that is, for consistent rules with $\cD=\cB$ and the curve \eqref{eq:GC}, on the observation spaces considered here. They show that, for one prescribed $R>0$, the inequality $\risk_{P,x_N}(\mu)\le G(R)+\mu/R$ holds with confidence $1-\beta$ \cite[Theorem~1 and eq.~(5)]{OOD}. With the same confidence, the bound $\Rh(\mu)$ holds for all budgets at once. For $\mu>0$ it is never larger than $G(R)+\mu/R$, for any $R$, and it is strictly smaller unless $G$ is constant on $(0,R]$. By part (d), no smaller bound can be deduced from the band alone. We remark that $P^\circ$ is a law compatible with the band, and it need not be the sampling law. For the unknown sampling law the bound may exceed the exact value in part (a), since $F_{x_N}$ may lie below $G$, and \cref{th:two} below limits the difference.

For ordered rules, the inequalities in part (c) hold with confidence at least $1-\beta$ for any curve such that $H_N(u)\le\beta$, by \cref{th:ordered}. For instance, let $0\le k<N$ and $0<\varepsilon<1$ be fixed before sampling, and consider any $R>0$, possibly dependent on the sample, such that $K_N(t)\le k$ for all $t<R$. Outside the event in \eqref{eq:binomial} we have $F_{x_N}(t)\le\varepsilon$ for all $t<R$, and part (a) gives $\risk_{P,x_N}(\mu)\le\varepsilon+\mu/R$ for all $\mu>0$. The probability that this bound fails, for some budget and some such $R$, is thus at most equal to the binomial sum in \eqref{eq:binomial}.

Part (b) refers to each law $Q$ in the ball, whereas the supremum over the ball may be equal to the single-radius bound. For instance, let $P$ be concentrated at zero on the real line, let $\Fail(x)=(R,\infty)$ and $0<\mu<R$. By moving a mass $\mu/(R+\delta)$ to the point $R+\delta$ we approach $F_x(R)+\mu/R=\mu/R$ as $\delta$ decreases to zero.

In general, however, the improvement is strict. To see the effect of the actual distances, let $\cZ=\mathbb R$, let $P$ be uniform on $[0,1]$, and minimize $x$ subject to $x\ge0$ and $x\ge z^{(i)}$ for all $i$. Here $F_{x_N}(t)=V_N+t$ for $0\le t\le x_N$. If $0<\mu<x_N^2/4$, the least value of $F_{x_N}(R)+\mu/R$ over $R$ is $V_N+2\sqrt\mu$. The average of $F_{x_N}$ over $(0,R)$ is instead $V_N+R/2$ for $R\le x_N$, so that part (a) gives $\risk_{P,x_N}(\mu)=V_N+\sqrt{2\mu}$, which is the exact value. In this example the failure set is open, and no accepted point has a nearest failure. The exact value is then approached by laws in the ball. If the point $z=x_N$ is also counted as a failure, then the exact value does not change, and it is attained. The same holds for the scenario programs of \cref{pr:slacks}, if the observations that satisfy the constraint with equality are counted as failures.

By \eqref{eq:inverse}, for $\Fail(x_N)\ne\varnothing$, $\mu>0$ and $0<\alpha<1$ we have $\Rh(\mu)\le\alpha$ if and only if $\mu\le B(\alpha)$, where
\begin{equation}\label{eq:budget}
   B(\alpha)=\int_0^\infty\bigl(\alpha-G(t)\bigr)_+\,dt .
\end{equation}
In words, one may specify a budget and read off the risk bound, or specify a risk limit and read off the certified budget, and both choices can be made after computing $x_N$. The budget certified by \eqref{eq:plain} is, instead, $\sup_{R>0}R(\alpha-G(R))_+$. Geometrically, the integrated bound uses the whole area that lies below the level $\alpha$ and above the band, and the single-radius bound uses the largest rectangle inscribed in it with a side on the vertical axis, possibly in the limit.

\begin{proof}
\emph{Part (a).} For any $R>0$ the following inequality holds pointwise,
\begin{equation}\label{eq:point}
       R\ind_{\{y\in\Fail(x)\}}\le d(z,y)+\int_0^R\ind_{\{z\in E_t(x)\}}\,dt .
\end{equation}
Indeed, if $y$ is a failure, then $z\in E_t(x)$ for all radii $t\ge d(z,y)$. Taking expectations under a coupling of $P,Q$, and then the infimum over the couplings, we obtain
\[
                R Q(\Fail(x))\le W_1(P,Q)+\int_0^R F_x(t)\,dt .
\]
Dividing by $R$ and minimizing, we have that $Q(\Fail(x))\le a$ for every $Q$ in the ball, where $a=\Lambda_\mu(F_x)$. Notice that $F_x$ tends to one at infinity.

For the reverse inequality put $c(v)=\int_0^\infty(v-F_x(t))_+\,dt$. By \eqref{eq:inverse}, $c(v)<\mu$ for $0<v<a$. We select the $v$ units of mass that are closest to $\Fail(x)$, i.e., all the observations with $D_x$ below the $v$-quantile of $D_x(Z)$, together with the fraction that is needed at the quantile. The selected mass at distance greater than $t$ is $(v-F_x(t))_+$, except possibly at the countably many atoms of $D_x(Z)$, hence its total distance is $c(v)$. We move this mass to $\Fail(x)$ and leave the rest in place. For any $\delta>0$, each selected $z$ can be moved to the first point of a fixed countable dense subset of $\Fail(x)$ that lies within distance $D_x(z)+\delta$ of $z$, which is a measurable choice. If $\delta$ is such that $c(v)+v\delta\le\mu$, the budget is sufficient, and the resulting law has $Q(\Fail(x))\ge v$. Letting $v$ increase to $a$ we obtain $\risk_{P,x}(\mu)=a$.

If nearest failures exist, the Borel set $\{(z,y):y\in\Fail(x),\ d(z,y)=D_x(z)\}$ projects onto $\cZ$, and the Jankov--von Neumann theorem \cite[Proposition~7.49]{BS} provides a universally measurable choice of a nearest failure $y$ for each $z$. Since $c(a)\le\mu$ by monotone convergence, we can directly take $v=a$, with no excess $\delta$, and the resulting law $Q^*$ attains the supremum. If $a=1$, all the mass is moved.

\emph{Part (b).} Consider an optimal coupling of $P$ and $Q$, which exists by tightness and lower semicontinuity, and let $m$ be the mass that it moves from outside $E_R(x)$ to $\Fail(x)$. Each unit of this mass is displaced by more than $R$, so that $m<\mu/R$, also if $m=0$. Hence $Q(\Fail(x))\le F_x(R)+m<F_x(R)+\mu/R$.

\emph{Part (c).} \Cref{th:transfer} provides the stated bounds for the probability that $F_{x_N}(t)\le G(t)$ for all $t$, and \cref{th:band} the value $1-\beta$. If $\Fail(x_N)$ is empty, there is nothing to prove. Otherwise, on this event, for $\mu>0$ the first inequality in \eqref{eq:robust} follows from part (a), since $\Lambda_\mu$ is monotone, and the second one from the monotonicity of $G$. At zero budget we use $Q=P$ and $E_0(x)=\Fail(x)$.

\emph{Part (d).} Put $x=x_N$ and $b=u_{\min_{A\in\cD(S_N)}|A|}$, the value corresponding to no marks, and give mass $b$ to any point of $\Fail(x)$. We group the observed points according to the radii at which they enter \eqref{eq:balls}. A point at distance $r$ enters either at $r$ or immediately after $r$, depending on whether the distance is attained or not. At equal distances we process the first group before the second, treating points with the same entry rule together. We start with no marks and add the groups in this order, assigning the increase in $G$ at each addition to one representative of the group. The groups of distance zero are included in this prescription. All the increments are nonnegative, and the final value is one. The resulting law satisfies $P^\circ(E_t(x))=G(t)$ for every $t\ge0$, since at each radius exactly the groups processed up to that radius contribute, in addition to the initial mass $b$. Part (a), applied to $P^\circ$, gives $\risk_{P^\circ,x}(\mu)=\Lambda_\mu(G)=\Rh(\mu)$ for $\mu>0$, and at zero budget both sides are equal to $G(0)$, which concludes the proof. \EoP

Part (a) is an instance of optimal transport duality \cite{BM,HW}, for which we have given a direct argument. As for part (d), Liang and Luo \cite[Theorem~4.1]{LL} show, for a bounded scalar variable, that an extremal distribution function in a uniform band about the empirical distribution function optimizes a whole class of monotone risk measures. Here, instead, the bounds must be realized on the original observation space, with the original metric and failure set. We also observe that a statistical procedure using additional information on the law or on the decision rule may give a smaller bound.

\begin{remark}[The tests must be preserved at every point]\label{rem:pointwise}
It is important that \cref{lem:pointwise} ensures equality at every point, and not only almost surely under $P$. To see this, take $\cZ=\{0,1,9,10\}$ with the usual distance, and $P$ uniform on $\{0,10\}$. We declare $1$ a failure if $0$ is absent from the sample, and $9$ a failure if $10$ is absent, while no other point fails. On the samples drawn from $P$ the nominal risk is zero, and the empty set is the only boundary. Yet, after one observation, the other endpoint is at distance one from a failure, so that the risk at radius one is $1/2$ on every sample. If the empty boundary were used with $u_0=1/4$, the reported bound would be $1/4$. There is no contradiction with \cref{th:band}, since the empty set fails \eqref{eq:trace} for these tests.
\end{remark}

\subsection{Computation for convex scenario programs}\label{sec:slacks}
Between consecutive jumps of $G$ the expression minimized in \eqref{eq:Lambda}, with $H=G$, has the form $a+b/R$. It thus suffices to evaluate it at the positive jump locations and to compare the results with one. For \eqref{eq:plain} we use the limit from the left at each such location.

Computing $K_N(t)$ requires two steps. First, we must find the observations that fail the test at level $t$, i.e., those that can be turned into a violation by a displacement of at most $t$. This requires the distance of each observation from the failure set $\Fail(x_N)$. If the constraint is affine in $z$, with coefficients not all zero, this set is a half-space, and the distance is simply the slack of the constraint divided by a norm of its coefficients. Second, we must find the smallest number of further observations needed to recover the decision, which in general requires a search over the determining sets. If the program is convex in $x$, the active constraints alone determine the solution. If their coefficients in $z$ are not all zero, they fail the test for every $t>0$, since they have zero slack, so that no further observation is needed, and $K_N(t)$ is just the number of observations that fail the test. We therefore consider the following class of programs, for which it suffices to sort the normalized slacks. The bounds of \cref{th:robust}, instead, hold for general scenario programs, including nonconvex ones.

Let $\cZ=\mathbb R^m$ with $d(z,y)=\|z-y\|$ for some norm, and let $\|\cdot\|_*$ be the dual norm. Consider the scenario program
\begin{equation}\label{eq:convex}
   \min_{x\in X_0}\ c(x)\qquad\text{subject to}\qquad
       a(x)^\top z^{(i)}\le b(x),\quad i=1,\ldots,N,
\end{equation}
where $X_0$ is a convex set, $c$ is convex, $a$ is affine and $b$ is concave. We assume that an optimal solution exists for every list of observations, and that it is unique, possibly after breaking the ties by minimizing further convex functions of $x$ in a prescribed order. The failure set is $\Fail(x)=\{z:a(x)^\top z>b(x)\}$, and we take $\cD=\cB$.

\begin{proposition}[Sorting the slacks]\label{pr:slacks}
Let $x_N$ be the solution of the scenario program \eqref{eq:convex}, under the hypotheses stated above on $X_0$, $c$, $a$, $b$ and on the existence and uniqueness of the solution. Consider the perturbation tests \eqref{eq:balls} for the distance $d(z,y)=\|z-y\|$, with $\cD=\cB$. Suppose that $a(x_N)\ne0$, and let
\begin{equation}\label{eq:slack}
     D_i=\frac{b(x_N)-a(x_N)^\top z^{(i)}}{\|a(x_N)\|_*},\qquad i=1,\ldots,N,
\end{equation}
with ordered values $0=D_{(0)}\le D_{(1)}\le\cdots\le D_{(N)}$. Then, $K_N(t)=\#\{i:D_i<t\}$ for every $t>0$. Consequently, for $\mu>0$,
\begin{equation}\label{eq:sorted}
   \Rh(\mu)=\min\left\{1,\ \min_{k:\,D_{(k)}>0}\ \frac{1}{D_{(k)}}
      \left(\mu+\sum_{j=0}^{k-1}u_j\,\bigl(D_{(j+1)}-D_{(j)}\bigr)\right)\right\},
\end{equation}
where the inner minimum is omitted if $D_{(N)}=0$.
\end{proposition}
In words, one solution of the program and one sort of its normalized slacks give the bound for all positive budgets. At zero budget we have $\Rh(0)=u_{s_N}$, where $s_N$ may be smaller than the number of zero slacks.

\begin{proof}
The largest value of $a(x_N)^\top y$ over the ball $\|y-z\|\le t$ is $a(x_N)^\top z+t\|a(x_N)\|_*$. Hence, for $t>0$, observation $i$ is marked if and only if $D_i<t$, where $D_i\ge0$ since $x_N$ is feasible. In particular, all the active constraints are marked.

We claim that the active constraints alone determine $x_N$. Otherwise, the solution $x'$ of the program with only these constraints would be strictly preferred to $x_N$, by uniqueness. Put $x_\lambda=(1-\lambda)x_N+\lambda x'$ and $g_i(x)=a(x)^\top z^{(i)}-b(x)$. By convexity,
\[
 g_i(x_\lambda)\le(1-\lambda)g_i(x_N)+\lambda g_i(x').
\]
For $0<\lambda<1$ the right-hand side is nonpositive for the active constraints and, for sufficiently small $\lambda$, strictly negative for all the inactive ones. Consider now the first objective, including those used to break ties, at which $x'$ improves on $x_N$. By convexity, $x_\lambda$ also improves on $x_N$ at this objective, and none of the preceding ones increases. This contradicts optimality in \eqref{eq:convex}.

The active set is therefore successful and contains a boundary. Since all active constraints are marked, \eqref{eq:count} gives $K_N(t)=|J_t|$. Thus $G(t)=u_j$ on $D_{(j)}<t\le D_{(j+1)}$ for $j<N$, and $G(t)=1$ beyond $D_{(N)}$. The expression minimized in \eqref{eq:Lambda} is continuous for $R>0$ and monotone on each interval. It tends to infinity at zero and to one at infinity. Evaluating it at the positive slacks gives \eqref{eq:sorted}, with repeated slacks contributing intervals of length zero. If all slacks vanish, $G(t)=1$ for every $t>0$ and $\Rh(\mu)=1$. \EoP

\begin{remark}[Extensions of \cref{pr:slacks}]\label{rem:scope}
\Cref{pr:slacks} is stated for the scenario program \eqref{eq:convex}, and we next discuss how it extends to more general problems. The proof uses two consequences of the structure of \eqref{eq:convex}, namely, that the active constraints are marked at every $t>0$, and that they alone determine the solution. Let us then replace the constraints in \eqref{eq:convex} by $f(x,z^{(i)})\le0$, where $f$ is convex in $x$ and continuous in $z\in\mathbb R^m$, while the hypotheses on $X_0$, on $c$ and on the existence and uniqueness of the solution remain the same. Let $D_i$ now be the distance of $z^{(i)}$ from $\Fail(x_N)=\{z:f(x_N,z)>0\}$. If this set is nonempty and $D_i=0$ for all the active constraints, then the conclusions of \cref{pr:slacks} hold with these distances in place of the normalized slacks, by the same proof.

The condition on the active constraints is satisfied, for instance, in the following two cases. In the first one, $f(x_N,\cdot)$ is convex and takes a negative value at some point. Indeed, on the line from this point through an active observation, $f(x_N,\cdot)$ becomes positive immediately beyond the observation. In the second one, each observation imposes finitely many constraints of the form in \eqref{eq:convex}, with nonzero coefficient vectors at $x_N$, and $D_i$ is then the smallest of the corresponding normalized slacks.

Convexity in $x$, instead, cannot be dropped in general. In the delivery problem, where the variables are integer, the active constraints alone may fail to determine the solution, and the minimization over the supports in \eqref{eq:count} is needed (\cref{sec:reading}).
\end{remark}

\subsection{Sharpness of the confidence level}
\Cref{th:robust}(d) states that the information in a given band is used as efficiently as possible. A different question is whether the confidence level attached to the robust bound can be improved. This is not obvious, since an error in the band may have no effect on the validity of the integrated bound. For example, let $P$ be uniform on $[0,1]$ with the usual distance, and consider a fixed decision that rejects only zero, with the empty determining set. Bringing the nearest $a$ units of mass to zero costs $\int_0^a t\,dt=a^2/2$, whence $\risk_{P,x}(\mu)=\min\{1,\sqrt{2\mu}\}$. If we estimate $F_x$ from one observation $z>0$, with $u_0=1/2$, then the band fails for $z>1/2$. Yet, the integrated bound holds for every $\mu\ge0$, since
\[
 \risk_{P,x}(\mu)=\min\{1,\sqrt{2\mu}\}
       \ \le\ \min\{1,1/2+\mu/z\}=\Rh(\mu),
\]
where we used $\sqrt{2\mu}\le 1/2+\mu$. One may then wonder whether a band with $95\%$ confidence could give a robust bound with, say, $99\%$ confidence, at least for one particular budget. The following theorem shows that this is not the case in general.

We compare three situations. In the first one a single law $Q$ is chosen before sampling, in the second one all the laws in a Wasserstein ball are allowed, and in the third one the budget itself may be chosen after sampling.

\begin{theorem}[Transfer under distributional shift]\label{th:shift}
Let $u$ be a confidence curve, and let $\widetilde{\mathcal R}$ be either of the bounds $\Rh$ and $\Rb$ in \eqref{eq:integrated} and \eqref{eq:plain}. For each $\mu\ge0$,
\begin{align}
 \sup_{W_1(P,Q)=\mu}\PP\{Q(\Fail(x_N))>\widetilde{\mathcal R}(\mu)\}
   &=\sup\PP\{\risk_{P,x_N}(\mu)>\widetilde{\mathcal R}(\mu)\}\nonumber\\
   &=\sup\PP\{\exists\,r\ge0:\risk_{P,x_N}(r)>\widetilde{\mathcal R}(r)\}
     =\cC_N(u).\label{eq:budgetsharp}
\end{align}
The suprema range over the metric spaces and laws, and over the rules satisfying \eqref{eq:trace} with measurable failure sets as in \eqref{eq:balls}. In the first supremum $Q$ is fixed before sampling. For ordered rules as in \cref{sec:order}, the three values are $H_N(u)$.
\end{theorem}

For the curve \eqref{eq:GC} the answer in all three cases is $\beta$. The upper bound follows from \cref{th:robust}(c) and \cref{th:band}. For the reverse inequality, $\beta$ can be approached even with strictly feasible linear programs having a unique optimizer and scalar observations on the real line. For a fixed sample size $N$ the construction uses at most $2N+1$ decision variables, independently of the number of possible observations. We remark that in these programs the possible observations are spaced sufficiently far apart with respect to the budget, and that their overall spread increases with their number. For a given problem, with a given metric, the probability of error may of course be smaller. The proof is given in Appendix~\ref{ap:shift}.

\subsection{How conservative are the bounds?}\label{sec:two}
The results above state that the bounds are valid, but they do not tell how far they are from the true risk. If the supports are unique, a lower bound is also available. We use the lower and upper confidence curves of Garatti and Campi \cite[Theorem~2]{GCrc}, which are applied to one test by Car\`e et al.\ \cite[Theorem~2]{post}, and which are obtained as follows. For $j\le N$ let
\begin{equation}\label{eq:two}
 \pi_j(\theta)=\frac{\beta}{2N}\sum_{m=j}^{N-1}\binom mj\theta^{m-j}
   +\frac{\beta}{6N}\sum_{m=N+1}^{4N}\binom mj\theta^{m-j}-\binom Nj\theta^{N-j}.
\end{equation}
For $j<N$ there are two positive zeros $\theta_j^-<\theta_j^+$, and for $j=N$ a single positive zero $\theta_N^+$. Put $l_j=(1-\theta_j^+)_+$ for $0\le j\le N$, $u_j=1-\theta_j^-$ for $j<N$ and $u_N=1$. The values $l_j$ and $u_j$ form the lower and the upper curve, respectively. In this subsection the band is computed from these curves, i.e., we write $G(t)=u_{K_N(t)}$ and $L(t)=l_{K_N(t)}$. For the perturbation tests and $\mu>0$ we put $\check R(\mu)=\Lambda_\mu(L)$, as in \eqref{eq:Lambda}.

\begin{theorem}[Two-sided bounds]\label{th:two}
Let $L$ and $G$ be the lower and the upper band computed from the curves $l_j$ and $u_j$ that are obtained from \eqref{eq:two}. Let the rule be consistent with $\cD=\cB$, let the support of $x_n$ be unique with probability one for every $n\le4N$, and let the tests be nested, with $\Fail(x)\subseteq E_t(x)$ for all $t$. Then,
\[
 \PP\{L(t)\le F_{x_N}(t)\le G(t)\ \text{for every }t\}\ge1-\beta .
\]
On this event, for the tests \eqref{eq:balls} and $\Fail(x_N)\ne\varnothing$, we have for every $\mu>0$
\[
 \check R(\mu)\le\risk_{P,x_N}(\mu)\le\Rh(\mu),\qquad
 \Rh(\mu)-\check R(\mu)\le\max_j(u_j-l_j)\le3\sqrt{\frac{\log(12N/\beta)}{2N}} .
\]
\end{theorem}
In words, the gap between the two bounds vanishes as $N$ increases, uniformly over all positive budgets. The proof of \cref{th:two} is given in Appendix~\ref{ap:two}. To see why uniqueness matters, take $N=3$, $\beta=1/4$ and $P$ uniform on two points. Consider the perturbation tests, and let the decision accept exactly the observed points. With probability $3/4$ both occur, one twice, so there are two supports, $K_N(0)=2$ and $F_{x_N}(0)=0$. Yet $\pi_2(1)=23/24>0$ and $\pi_2(1/3)<0$, hence $l_2>0$ and the lower band fails at $t=0$ with probability at least $3/4$. Multiple supports also arise in the delivery problem below.

\section{Numerical examples}\label{sec:example}
We illustrate the results on two problems. The first one is the integer program of the introduction, which has many supports of different sizes, and we follow in detail the computation of the bounds from a single sample of size $N=200$. The second one is a linear program, to which \cref{pr:slacks} applies, and we use it to examine how the bounds behave over many samples of increasing size. Throughout the section we use $\beta=0.05$ and the curve \eqref{eq:GC}. The sampling laws are used only to generate the data and to compute the exact risks for comparison, whereas the decisions and the bounds are computed from the observations alone.

\subsection{Capacity of a delivery service}\label{sec:reading}
A carrier dedicates $x_r$ vans to route $r$, $r=1,2$. Each van carries six orders, and each route serves at most 31 customers. Given the order counts $z^{(i)}=(z_1^{(i)},z_2^{(i)})$ on $N$ days, the carrier solves
\[
   \min_{x\in\mathbb Z_+^2}\ x_1+x_2
      \qquad\text{subject to}\qquad 6x_r\ge z_r^{(i)},
         \quad r=1,2,\quad i=1,\ldots,N .
\]
A failure, that is, a shortage, occurs if the orders on either route exceed its capacity. We measure the change from $z$ to $y$ by $|z_1-y_1|+|z_2-y_2|$ on $\{0,\ldots,31\}^2$, so that the budget is expressed in orders per day. Allowing orders to be removed as well as added does not alter the sets in \eqref{eq:balls}, since removing orders cannot cause a shortage.

\emph{Data.} The 31 customers on each route place an order independently with probability $1/2$, independently from day to day. In order to reproduce the sample, initialize Python's \texttt{random.Random} with seed 3 and, for each day and then each route, sum 31 successive calls to \texttt{randrange(2)}. We selected this sample since it shows how the best support may change with the radius.

\emph{Decision and supports.} The peak counts are 24 and 22, which give four vans, and thus a capacity of 24 orders, on each route. Since three vans carry 18 orders, a day with at least 19 orders on a route makes the fourth van necessary. This happens on both routes on four days, on the first route alone on 29 days, and on the second route alone on 26 days. Thus, there are four supports of size one and $29\cdot26=754$ of size two. For a sampled day, the distance to failure is $25-\max\{z_1^{(i)},z_2^{(i)}\}$.

\emph{Extra orders on a fresh day.} The next table shows how the observations lead to the band, where each column applies on $[t,t+1)$ and the last row is rounded to six decimal places.
\[
\setlength{\arraycolsep}{7pt}
\begin{array}{lrrrrr}
\toprule
 \text{Extra orders }t &0&1&2&3&4\\
\midrule
 \text{Marked days }|J_t(S_N)|&0&1&3&8&20\\
 \text{Days to add}&1&1&1&0&0\\
 \text{Count }K_N(t)&1&2&4&8&20\\
 \text{Risk bound }G(t)&0.033689&0.043418&0.060717&0.091425&0.172065\\
\bottomrule
\end{array}
\]
At $t=0$ there are no marked days. Day 25, with orders $(21,20)$, suffices by itself to determine the fleet, so that $K_N(0)=1$. The risk bound is $u_1\simeq 3.37\%$, although no shortage was observed. At $t=2$ the marked days are 57, 89 and 195, all of which require a fourth van on the first route alone, and adding day 25 gives $K_N(2)=4$. At $t=3$ eight days are marked, including day 89 with orders $(24,15)$ and day 200 with orders $(14,22)$, which together determine the fleet. Although none of the four supports of size one is marked, we thus have a support of size two among the marked days, and $K_N(3)=8$.

At a risk limit of $10\%$, the largest integer increase that we can certify is therefore three orders per day, with a risk bound of about $9.14\%$. At four orders the bound is about $17.21\%$, hence the data leave open whether the fleet meets the requirement. It is worth comparing this result with the one given by the union bound. Even if the carrier restricted the search in advance to the four values $t=0,1,2,3$, replacing $\beta$ by $\beta/4$ in \eqref{eq:GC} would give a bound of $10.30\%$ at $t=3$, and only two extra orders could be certified.

\emph{A change in the law of the demand.} We now keep the same fleet and allow the law of the daily orders to change. At confidence $95\%$ and for a risk of at most $10\%$, only the first four intervals contribute to the area in \eqref{eq:budget}, and we obtain
\[
    B(0.10)=\sum_{t=0}^3(0.10-G(t))=0.170751,
 \qquad \sup_{R>0}R(0.10-G(R))_+=0.117848 ,
\]
where the values are rounded. The second value corresponds to the rectangle of height $0.10-G(2)$, in the limit as $R$ increases to three from below. The integrated bound thus increases the certified budget by approximately $45\%$.

\begin{figure}[htbp]
\FIGURE{%
\begin{tikzpicture}[font=\footnotesize]
\definecolor{deepblue}{RGB}{19,73,108}
\definecolor{shadeblue}{RGB}{201,225,235}
\definecolor{ochre}{RGB}{154,75,24}
\begin{scope}[x=1.09cm,y=0.224cm]
\node[anchor=west,font=\small\bfseries] at (-.48,20.8) {(a) Budget at a given risk};
\fill[shadeblue] (0,10)--(4,10)--(4,9.14245)--(3,9.14245)--(3,6.07173)--(2,6.07173)--(2,4.34184)--(1,4.34184)--(1,3.36891)--(0,3.36891)--cycle;
\draw[black!55] (0,18.2)--(0,0)--(4.82,0);
\foreach \i in {0,5,10,15}{\draw[black!55] (0,\i)--(-.08,\i) node[left,text=black]{\i};}
\foreach \i in {0,...,4}{\draw[black!55] (\i,0)--(\i,-.3) node[below,text=black]{\i};}
\draw[deepblue,line width=1.1pt] (0,3.36891)--(1,3.36891)--(1,4.34184)--(2,4.34184)--(2,6.07173)--(3,6.07173)--(3,9.14245)--(4,9.14245)--(4,17.20648)--(4.75,17.20648);
\draw[black!65] (0,10)--(4.8,10);
\draw[ochre,densely dashed,line width=.9pt] (0,6.07173) rectangle (3,10);
\node[anchor=west] at (.12,12.0){$\alpha=10\%$};
\node[anchor=east,deepblue] at (3.92,16.9){$G(t)$};
\node at (2.4,-3.1){Radius $t$};
\node[rotate=90] at (-.88,9){Probability (\%)};
\end{scope}
\begin{scope}[shift={(7.58cm,0)},x=.217cm,y=.224cm]
\node[anchor=west,font=\small\bfseries] at (-2.4,20.8) {(b) Risk at a given budget};
\draw[black!55] (0,18.2)--(0,0)--(25.6,0);
\foreach \i in {0,5,10,15}{\draw[black!55] (0,\i)--(-.4,\i) node[left,text=black]{\i};}
\foreach \i/\lab in {0/0,5/.05,10/.10,15/.15,20/.20,25/.25}{\draw[black!55] (\i,0)--(\i,-.3) node[below,text=black]{$\lab$};}
\draw[black!38,thin] (0,10)--(25.6,10);
\draw[black!45,dotted,line width=.8pt] (16.6667,0)--(16.6667,14);
\draw[ochre,densely dashed,line width=1pt] (0,3.36891)--(1.94587,5.31477)--(10.37936,9.53152)--(25,14.40507);
\draw[deepblue,line width=1.1pt] (0,3.36891)--(.97293,4.34184)--(4.43272,6.07173)--(13.64488,9.14245)--(25,11.98123);
\draw[black!85,line width=.85pt] (0,.08777)--(.24464,.33241)--(1.70889,1.06454)--(7.28505,2.92326)--(23.39361,6.95040)--(25,7.27167);
\foreach \y/\c in {11.62729/ochre,9.89790/deepblue,5.26866/black}{\fill[\c] (16.6667,\y) circle[radius=1.55pt];}
\node[anchor=east,ochre] at (15.8,13.8){Single radius};
\node[anchor=west,deepblue] at (17.2,8.75){Integrated};
\node[anchor=west] at (5.7,1.55){Known law};
\node at (16.6667,15.8){$\mu=1/6$};
\node at (12.5,-3.1){Transport budget $\mu$};
\node[rotate=90] at (-4.35,9){Risk (\%)};
\end{scope}
\end{tikzpicture}}%
{At a risk limit of $10\%$, the shaded area gives the budget certified by the integrated bound, and the dashed rectangle the one certified by a single radius, in the limit. The three dots show the two bounds and the exact risk at $\mu=1/6$.\label{fig:area}}{}
\end{figure}

Consider next an average change of at most one order every six days, i.e., $\mu=1/6$. The minimum in \eqref{eq:Lambda}, with $H=G$, occurs at $R=4$, giving
\[
          \Rh(1/6)=\frac{1/6+G(0)+G(1)+G(2)+G(3)}4=0.098979 ,
\]
whereas the best single-radius bound is $0.116273$, obtained as $R$ increases to three from below. If a single support is used at all radii, the integrated bound is $0.100784$ for the best support of size one, and $0.101411$ for the best support of size two. Hence, among these bounds, only the integrated one with the support allowed to change with the radius certifies the required service level.

For reference, under the generating law the distance to failure has distribution function
\[
        F_{x_N}(t)=1-\PP\{X\le24-t\}^2,\qquad X\sim\operatorname{Binomial}(31,1/2),
\]
at the integers $t\ge0$. Moving the nearest mass to failure first gives the exact worst risk $0.052687$ at budget $1/6$. The curves are compared in \cref{fig:area}. We remark that these computations describe one sample, which we selected for illustration, whereas the confidence level of $95\%$ in \cref{th:band} and \cref{th:robust} refers to the drawing of the sample, before any such selection.

\subsection{A blending problem over repeated samples}\label{sec:repeated}
A plant draws water from ten wells. The salt concentrations $z=(z_1,\ldots,z_{10})$ vary from day to day and are measured in mg/L. If a fraction $w_k$ of the water is drawn from the $k$th well, then the concentration in the mixture is $w^\top z$. We wish to fix the proportions once and for all. Given $N$ independent observations $z^{(i)}$ drawn from an unknown law $P$, we choose the blend for which the largest observed concentration $b$ is as small as possible, that is, we solve the scenario linear program
\[
   \min_{w,\,b}\ b
   \qquad\text{subject to}\qquad w^\top z^{(i)}\le b,\quad i=1,\ldots,N,
   \qquad w\ge0,\quad b\ge0,\quad \sum_{k=1}^{10}w_k=1 ,
\]
taking the first $w$ in the lexicographic order in case of ties. We denote the solution by $x_N=(w_N,b_N)$ and ask how often the concentration can exceed $b_N$ if the blend is kept fixed and the joint law of the concentrations changes.

We use $d(z,y)=\|z-y\|_\infty$, so that $W_1(P,Q)\le1$ allows, for instance, all the concentrations to increase by one mg/L every day, or by 20 mg/L on just $5\%$ of the days. Since $w$ is nonnegative with dual norm $\|w\|_1=1$, the distances $D_i$ in \cref{pr:slacks} are simply the slacks $b_N-w_N^\top z^{(i)}$ of the linear program.

\emph{Data.} On a regular day the ten concentrations are jointly Gaussian, with mean $490-10k$ for well $k=1,\ldots,10$, standard deviation $40$ and pairwise correlation $0.3$, in mg/L. With probability $0.1$ the day is dry, and the mean of well $k$ increases by $20k$, with the same covariance matrix. The wells with less salt on regular days are therefore those with more salt on dry days, and the optimal blend has to balance the two cases. Negative concentrations have negligible probability under this law, and we take $\cZ=\mathbb R^{10}$. For a given blend, the concentration in the blended water is distributed as a mixture of two Gaussian laws, both with variance $40^2(0.3+0.7\|w\|_2^2)$, so that $F_{x_N}(t)$ is available in closed form. The exact robust risk is then computed as $\Lambda_\mu(F_{x_N})$ for $\mu>0$, by \cref{th:robust}(a).

\emph{Results.} For each $N$ we draw $10{,}000$ independent samples, and we solve the linear program and sort its slacks for each of them. The $i$th sample, $i=0,\ldots,9999$, is generated by NumPy's \texttt{default\_rng} with seed $[20261224,N,i]$. We draw first the type of each day, then, for each day, a Gaussian factor common to all the wells, and finally an independent Gaussian factor for each well and day. The programs are solved with HiGHS, through SciPy. The count at zero radius is the number of observations with positive multipliers, which is the size of the support in the nondegenerate case. The next table reports, in percent, the averages of the exact robust risk and of the two bounds at $\mu=1$. The last column gives the fraction of the samples on which $F_{x_N}(t)>G(t)$ for some $t\ge0$, whose expected value is at most $5\%$ by \cref{th:band}.
\[
\setlength{\arraycolsep}{9pt}
\renewcommand{\arraystretch}{1.16}
\begin{array}{rcccc}
\toprule
 N & \text{Exact }\risk_{P,x_N}(1) & \text{Integrated }\Rh(1) & \text{Single-radius }\Rb(1) & \text{Band failures}\\
\midrule
   200 & 7.84 & 12.87 & 15.00 & 3.96\\
  1000 & 4.45 & \phantom{0}5.84 & \phantom{0}7.53 & 3.40\\
  5000 & 3.03 & \phantom{0}3.45 & \phantom{0}4.70 & 3.52\\
 20000 & 2.39 & \phantom{0}2.55 & \phantom{0}3.53 & 3.53\\
\bottomrule
\end{array}
\]
In these simulations the integrated bound approaches the exact risk as $N$ increases. Its average excess decreases from $5.0$ percentage points at $N=200$ to $0.2$ at $N=20000$, while for the best single-radius bound the excess decreases from $7.2$ to $1.1$ points. The advantage of using the whole band is larger at the larger of the two positive budgets that we tested. For $N=5000$ and $\mu=5$, for instance, the two excesses are $0.6$ and $4.6$ points, respectively.

The band fails at some radius on $3.4\%$ to $4.0\%$ of the samples, hence for this law the confidence level is not far from the stated one. We remark that this level refers to all the radii jointly. At the single budget $\mu=1$ the integrated bound is below the exact risk much more rarely, that is, on at most $0.05\%$ of the samples for each $N$ in the table, since an error at one radius can be offset in the integral by the margin available at other radii.

At zero budget the average bound is about three times the average nominal risk, for every $N$ in the table. This does not contradict the sharpness of the confidence level, which refers to the least favorable case. Since the support has only four or five observations on average, the risk varies considerably from one sample to another, and a bound that holds with confidence $95\%$ can then be expected to exceed its average by a substantial factor. These figures describe the typical behavior for one sampling law, whereas the guarantees hold for all of them.

\section{Conclusions}\label{sec:end}
In this paper, we have given a tight version of the bound of \cite{OOD} on the risk of a scenario decision under a change of the sampling law. The exact worst-case risk over a Wasserstein ball depends on the probability that a perturbation of the observation causes a violation, at \emph{all} perturbation radii, and this probability can be bounded at all radii at once, from the same sample that determined the decision and with no loss of confidence. The resulting bound holds for all budgets, it is the smallest one implied by the band, and, for the curve \eqref{eq:GC}, its confidence level cannot be improved in general. More generally, the band is valid for any nested family of tests. Its confidence level, which was known to be sharp for a single compression \cite{PT}, is attained for the entire family. For ordered rules, which include scenario programs with ties resolved by a fixed preference order, the sharp binomial bound on the nominal risk \cite{D} holds with the same value for all the tests together.

We remark that the decision rule, the family of tests and the confidence curve need to be prescribed before sampling, and that the Wasserstein ball is centered at the unknown sampling law. The observations from $P$ alone provide no information on how far the future law $Q$ may be, and the budget must therefore come from knowledge of the application. If no budget can be specified, the area in \eqref{eq:budget} may be used in the opposite direction, as a measure of the change that the decision can withstand at a given risk.

Several interesting aspects remain open to further investigation. A first one is to move from certification to design. The band assesses a decision that has already been computed, whereas one may wish to select, among several candidate decisions, the one with the best compromise between cost and certified budget. The guarantee should then hold for all the candidates at once, and their failure sets are in general not nested. A second direction concerns decisions that modify the law of the future observations, as happens with prices or with control policies. Our bounds cover a single change of this kind, since $Q$ may depend on $x_N$, but not a sequence of decisions, each one computed from data generated under the previous ones. Also, a few observations from the new law could be used to infer the budget, which is here left to the user. Moreover, for the losses of \cref{sec:tests} the band bounds the whole distribution of the cost. With some additional information on the largest costs, it would be interesting to derive from it guarantees on the expected cost, or on its conditional value-at-risk, under a change of law. Finally, the sharpness in \cref{th:shift} refers to the least favorable case, and it is not clear how much the bounds can be improved for laws that are smooth near the failure set, without losing the distribution-free character of the guarantee.

\begin{APPENDICES}
\renewcommand{\theHsection}{app.\Alph{section}}
\normalsize

\section{Proof of Theorem~\ref{th:transfer}}\label{ap:transfer}
We start by proving the upper bounds in \eqref{eq:transfer}, for which we construct the selection $c_\eta$. We then prove the reverse inequalities, and finally we compare the values for multisets and for lists. We fix a Borel injection of the observation space into $(0,1)$ and use it to order the observations. Selections, including selected positions, are required to be Borel measurable.

\emph{Construction of the selection.} Put $v_j=\min\{1,u_j+\eta\}$. For each count $j$ we collect the observations common to all the tests of probability larger than $v_j$,
\begin{equation}\label{eq:core}
            C_j(x)=\bigcap_{t:F_x(t)>v_j} E_t(x),
         \qquad \bigcap_{\varnothing} E_t(x)=\cZ .
\end{equation}
The sets $C_j(x)$ increase with $j$, and nesting gives $P(C_j(x))\ge v_j$. Indeed, the qualifying levels form a final interval, and we may use its least element, if it has one, or a decreasing sequence tending to its infimum. On a finite list, a single qualifying test realizes the intersection whenever one qualifies, since only finitely many distinct sets of positions can be marked.

Membership in $C_j(x)$ is measurable. To see this, we use a countable dense set of levels, including any endpoints in $\mathcal I$. The infimum of its qualifying levels is measurable in $x$, with value $+\infty$ if none qualifies. We then intersect the qualifying tests in the countable set, including also the test at the infimum whenever it belongs to $\mathcal I$ and qualifies. This countable construction gives \eqref{eq:core} even at a jump.

On a list $T$ of length $n\le N$ put
\[
 I_j(T)=\{i:z_i\in C_j(x(T))\},\qquad
 m_j(T)=\min_{A\in\cD(T)}|A\cup I_j(T)|.
\]
Starting at $j=0$, we stop at the first $j<n$ for which $m_j(T)\le j$ and, if there is none, we select the entire list. For $n>N$ the entire list is always selected. At a stop we have $m_j(T)=j$, since the $m_i(T)$ are nondecreasing and $m_{j-1}(T)>j-1$ if $j>0$. We then select among
\begin{equation}\label{eq:choice}
                   W=A\cup I_j(T),\qquad A\in\cD(T),\quad |W|=j .
\end{equation}
For multisets we choose the lexicographically first sorted multiset $T_W$, using the fixed Borel order. For lists we choose the lexicographically first increasing tuple of positions $W$.

When $n=N$, a violation at count $k$ by more than $\eta$ implies $m_k(T)\le k<N$. Conversely, at a stop $j<n$ some test qualifies, since otherwise $m_j(T)=n$. A qualifying test realizing the intersection on $T$ has count $j$ and probability greater than $v_j$. This proves the first equality in \eqref{eq:path}. The same argument with $\eta=0$ shows that the event of an error anywhere in the band is measurable, since it is the union of the finitely many events $m_j(T)\le j$ for $j<N$ with $v_j=u_j$. We need the positive slack only to infer a strict inequality for the probability of a change in the selection.

\emph{Deletion property.} We next verify that deleting unselected observations does not modify the selection. Suppose that we keep $W$ and any portion of the other observations. By \eqref{eq:trace} all the tests remain the same. For $i\le j$, all the positions in $I_i(T)$ remain, since $I_i(T)\subseteq I_j(T)$. The available determining sets can only decrease in number, and the chosen one remains available. Hence, neither an earlier stop nor an earlier choice is possible. Moreover, renumbering the remaining positions does not alter lexicographic comparisons, and with exactly $j$ positions left the entire sublist is returned. For multisets, any realization of the selection can serve as $W$, by symmetry. This proves the required deletion property in both cases.

\emph{Probability of change.} Suppose now that the selected $M$ has size $j<n$. If adding $z$ to $M$, at any one position in the list case, returns $M$, then the selection on the enlarged sample stops at $j$. The returned sublist contains a determining set for the enlarged sample. Thus its tests agree with those on $M$ and hence with those on $T$. For $z\in C_j(x(T))$, however, the selection would have to contain every copy of $z$, that is, one more than in $M$. Thus, the probability of change in either experiment is at least $P(C_j(x(T)))\ge v_j>u_j$, where $v_j<1$ since a test qualifies. A selection of size $N$ cannot violate $u_N=1$, hence \eqref{eq:path} is proved. Letting $\eta$ decrease to zero yields the upper bounds in \eqref{eq:transfer}.

\emph{Lower bounds.} Conversely, we take the output of the compression as the decision. For multisets, we take all the index realizations of the selected multiset as determining sets, and for lists we take the selected positions as the sole determining set. We use the same test at every $t$, declaring failure when the addition changes the multiset or, for lists, when every insertion changes the returned list. The deletion property gives \eqref{eq:trace}. Each omitted observation passes the test, as one sees by keeping it together with the selected positions. Thus, the count is precisely the size of the selection, and the test probability is the corresponding probability of change.

\emph{Multisets and lists.} It remains to compare the two values. The lower inequality follows from the inclusion of the two classes of decision rules and \eqref{eq:transfer}. For the upper one, fix a stable selection $d$ and a Borel total order of the observations. We sort each multiset, apply $d$, and return the multiset of the selected entries. This compression is preferent. Indeed, the sorted version of any intermediate multiset can be realized as a sublist containing the selected positions, also in the presence of ties. Moreover, if an addition does not change the selected multiset, then insertion in sorted order does not change the returned list. Thus, the multiset probability of change dominates $\phir_d$ on the sorted list.

We next partition $(0,1)$ into dyadic intervals of length $2^{-m}$, and we order their inverse images under the Borel injection by a uniform random permutation, using the injection within each cell. For each fixed order, the probability of a violation by $d$ on the sorted sample is at most $\cC_N(P,u)$. As $m$ increases, distinct values of any given sample eventually occupy distinct cells. Thus, by bounded convergence, the same bound holds when we group equal observations into consecutive blocks and permute the blocks uniformly.

Conditional on the multiset, all the distinct arrangements of the original sample are equally likely. Among them, the arrangements in which each value occurs in one block are precisely the equally likely orders of the blocks. Consequently, the probability of a violation on the original sample \emph{and} of having one block per value is at most the probability of a violation after permuting the blocks. The complementary arrangements contain $Z_i=Z_k\ne Z_j$ for some $i<j<k$, which proves the bound.

Finally, we attach to the observations independent random variables, uniform on $(0,1)$. A rule on lists may ignore them, as may all its tests. Its probability of error is then the same, and the enlarged law is atomless. This proves equality after taking the suprema over the laws, which concludes the proof. \hfill$\square$

\section{Proof of Theorem~\ref{th:affine}}\label{ap:affine}
Let $L=\max\{j:u_j<1\}$. For $j\le L$ we have $q_j=1-a-bj$. We set $w_j=0$ for $j>L$ and put
\begin{equation}\label{eq:affweight}
   w_j=\binom Nj q_j\sum_{\ell=0}^{L-j}(-1)^\ell
                  \binom{N-j}{\ell}q_{j+\ell}^{\,N-j-1},\qquad 0\le j\le L .
\end{equation}
We first show that these numbers are nonnegative. Write $d=N-j$. For $d=1$ the sum equals one. For $d\ge2$ we divide the sum by $b^{d-1}(d-1)!$, and we claim that the result is the density of the sum of $d$ independent uniforms on $(0,1)$ evaluated at $q_j/b$. Indeed, inclusion and exclusion of coordinates above one in the positive simplex gives
\[
 \operatorname{vol}\{x\in[0,1]^d:\textstyle\sum_i x_i\le z\}
     =\frac1{d!}\sum_{\ell=0}^d(-1)^\ell\binom d\ell(z-\ell)_+^d .
\]
The claim follows by differentiating with respect to $z$ since, in view of $a+bN\ge1$, the sum in \eqref{eq:affweight} includes all the nonzero terms of the resulting expression at $z=q_j/b$.

We next verify \eqref{eq:weights} with equality. We substitute \eqref{eq:affweight} on the left, divide by $\binom Nj$ and write $m=j+r$. We then group the terms according to $s=r+\ell$. The term $s=0$ is $q_j^{N-j}$. For $1\le s\le L-j$, we factor out $\binom{N-j}s q_{j+s}^{N-j-1-s}$, and the remaining sum is
\begin{align*}
 \sum_{r=0}^{s}(-1)^{s-r}\binom sr q_j^r(q_j-br)q_{j+s}^{s-r}
     &=q_j(q_j-q_{j+s})^s-bs q_j(q_j-q_{j+s})^{s-1}=0 ,
\end{align*}
since $q_j-q_{j+s}=bs$. \Cref{pr:weights} now proves the result. For \eqref{eq:KS} take $b=1/N$ and observe that clipping at one cannot change any strict violation. \hfill$\square$

\section{Proof of Theorem~\ref{th:ordered}}\label{ap:ordered}
We extend the interpolation argument of \cite[Appendix~A.2]{D}, in which a different test must now be allowed on each sample. The plan is to bound the fraction of the erroneous samples in a finite pool of observations, by associating linearly independent functions with them, and then to let the size of the pool tend to infinity. If $u_0=1$ both sides of \eqref{eq:ord} are zero, hence we assume $u_0<1$ and put $L=\max\{j:u_j<1\}$.

Fix a pool of $h\ge N$ observations with labels $1,\ldots,h$, retaining the original order in each sublist, and integers $0\le a_0\le\cdots\le a_L\le h$. Call an $N$-subset $I$ bad if some test at the decision on $I$ gives count $j\le L$ on $I$ and marks at least $a_j$ observations in the \emph{whole pool}. Let $Y_{(1)}<\cdots<Y_{(N)}$ be the labels of a uniform $N$-subset of $[h]$. We show that the fraction of bad sets is at most
\begin{equation}\label{eq:finite}
                \PP\{\exists\,j\le L:Y_{(j+1)}>a_j\}.
\end{equation}
Notice that the whole pool includes the observations used for design. Counting only the omitted violations would change the indices in this comparison.

For each bad $I$ we fix one witnessing test $E_t(x)$, where $x$ is its decision. We choose a determining set minimizing \eqref{eq:count} and let $W$ be its union with the marked indices of $I$, so that $|W|=j$, and we put
\[
       D_I=\{\ell\in[h]\setminus W:z_\ell\notin E_t(x)\}.
\]
Then, $I\setminus W\subseteq D_I$ and $|D_I|\le h-a_j$. We choose distinct real numbers $b_1,\ldots,b_h$, and we construct an $N$ by $h$ matrix with a coordinate row $e_i^\top$ for each $i\in W$. For $i\in I\setminus W$ we take the row $(p_i(b_1),\ldots,p_i(b_h))$, where
\[
                    p_i(z)=\prod_{\ell\in D_I\setminus\{i\}}
                                    \frac{z-b_\ell}{b_i-b_\ell}.
\]
For an $N$-set $I'$ we denote by $f_I(I')$ the determinant on the columns $I'$ in increasing order. Interpolation shows that $f_I(I)=\pm1$.

We next order the bad sets by increasing rank, as defined by \eqref{eq:rank} on the pool. Within each rank, we group them according to their common tests, ordering the groups arbitrarily. For each group, we list the distinct traces of the tests on the pool by increasing inclusion, and we order the sets in the group lexicographically by their numbers of marked observations in the successive traces, smaller counts first. Remaining ties are resolved arbitrarily.

If $f_I(I')\ne0$, the coordinate rows imply $W\subseteq I'$. Thus $w(I')\ge w(W)=w(I)$. At equality $W$ contains a determining set for each of $I$ and $I'$, hence \eqref{eq:trace} places them in the same group. At every trace up to and including the witness trace, $I'$ contains all the marked indices of $I$. An additional mark at the witness trace places $I'$ strictly later. Otherwise $I'\setminus W\subseteq D_I$, and interpolation forces $I'=I$. Thus the matrix of the $f_I(I')$ is triangular with nonzero diagonal and the rows are linearly independent.

We expand each row of each defining matrix in the common basis $(b_1^\ell,\ldots,b_h^\ell)$, $0\le\ell<h$, numbered from one. The $N-j$ polynomial rows have degree less than $h-a_j$. By multilinearity and alternation, the functions $f_I$ lie in the span of the determinants on basis rows indexed by $N$-sets $J$ satisfying
\[
                           |J\setminus[h-a_j]|\le j
                               \quad\text{for some }j\le L .
\]
The number of such sets bounds the number of independent functions, whence, reflecting the labels by $i\mapsto h+1-i$ and dividing by $\binom hN$, we obtain \eqref{eq:finite}.

For clarity, we also verify that the event that a given set is bad is measurable. For each $j\le L$ define the cut as the infimum of the levels at which the pool contains at least $a_j$ marks, with $\inf\varnothing=+\infty$. Its location is measurable, as one sees by testing a countable dense set including the endpoints of the interval, when present. We check the cut itself if it belongs to the interval. A witness strictly above the cut can be moved down to a level of the dense set still above the cut, which maintains the required number of pool marks and can only decrease the design count. Since $a_j$ is nondecreasing, testing for a count at most $j$ and at least $a_j$ pool marks for some $j$ gives precisely the bad event.

Finally, we draw the pool independently from $P$ and take $a_j=\lfloor hu_j\rfloor+1$. Conditional on any fixed $N$ indices, their sublist in its original order has the law of $S_N$ and is independent of the remaining observations. Thus, after averaging, we can use the first $N$ for design. For each fixed design sample on which the band fails, we fix a witnessing test. The fraction of marks in the entire pool converges almost surely, conditionally on this sample, to a value strictly greater than $u_j$, hence the conditional probability of being counted tends to one. By Fatou's lemma, the probability of failure is bounded by the lower limit of the expected fractions of bad sets. The normalized ordered labels in \eqref{eq:finite} converge in law to the uniform order statistics, since the chance of a repeat in $N$ independent uniform draws from $[h]$ tends to zero. This gives $H_N(u)$ as an upper bound. Equality is obtained with a singleton feasible decision set in the uniform experiment of \eqref{eq:H}, which concludes the proof. \hfill$\square$

\section{Proof of Theorem~\ref{th:shift}}\label{ap:shift}
The three probabilities in \eqref{eq:budgetsharp} are nondecreasing from left to right after taking the indicated suprema. The upper bounds follow from \cref{th:robust}(c) and \eqref{eq:ord}, using the equality of the two suprema over laws in \cref{th:transfer}. We prove the lower bounds with $Q$ chosen before sampling.

The strict exceedance events below are measurable for completed probabilities. Indeed, for any fixed $z_0\in\cZ$, the failure set is nonempty precisely when $z_0\in E_n(x)$ for some positive integer $n$, and both radius infima can be taken over the positive rationals, by approaching each radius from below. Existence of a law $Q$ and, where applicable, of a budget giving a strict exceedance is then a projection of a Borel event on standard Borel spaces. Here we use the space of laws with finite first moment, equipped with $W_1$.

\subsection{Reduction to a finite sampling law}
Fix a law $P$ and a preferent multiset compression $c$ as in \eqref{eq:C}. Draw an infinite sequence $Z_1,Z_2,\ldots$ independently from $P$. For the moment fix the first $h$ values. On the labels $1,\ldots,h$ take the uniform law $P_h$ and add a point $\star$ of probability zero. The decision on a list of ordinary labels is the multiset $M$ selected by $c$ on the corresponding values. Its determining sets are all realizations of $M$ on the list. Declare label $i$ a failure if $c(M\uplus\{Z_i\})\ne M$, and always declare $\star$ a failure for these decisions. On lists containing $\star$ take an additional decision accepting everything and use the whole list as its sole determining set. Preference implies \eqref{eq:trace}.

Give all distinct pairs the same distance $D_h>\mu$, with $D_h\to\infty$, and put $Q_h=(1-\tau_h)P_h+\tau_h\delta_\star$, where $\tau_h=\mu/D_h$ and $\delta_\star$ denotes unit mass at $\star$. Then $W_1(P_h,Q_h)=\mu$. Every sampled label outside any realization of $M$ is accepted, by preference. Thus $K_N(t)=|M|$ for $0\le t<D_h$. Letting $R$ tend to $D_h$ from below shows that $\widetilde{\mathcal R}(\mu)\le u_{|M|}+\tau_h$, also at zero budget.

To evaluate the probability of an error, average also over the original $Z_i$. The probability of sampling distinct labels tends to one. Conditional on distinctness we may by symmetry take the sampled labels to be $1,\ldots,N$. Then $M=c(S_N)$ and
\[
  P_h(\Fail(M))=\frac1h\sum_{i=1}^h
     \ind_{\{c(M\uplus\{Z_i\})\ne M\}}\longrightarrow \phi_c(S_N)
                  \quad\text{almost surely}
\]
by the strong law applied to $i>N$, conditionally on $S_N$. Since $Q_h(\Fail(M))\ge P_h(\Fail(M))$ and $\tau_h\to0$, every strict violation of $u_{|M|}$ by $\phi_c(S_N)$ eventually leads to a strict violation of $\widetilde{\mathcal R}(\mu)$. Fatou's lemma then gives the required lower bound on the limiting average. For each $h$ the supremum over deterministic choices of the $h$ values is at least their average error probability. Taking the supremum over $P,c$ proves the general assertion.

\subsection{Ordered decisions and linear programs}
Suppose $u_0<1$ and let $m=\max\{j:u_j<1\}$. Fix $R>0$ such that $u_m+\mu/R<1$. We shall show that, for an appropriate sequence of linear programs and laws fixed before sampling, the probability that $Q(\Fail(x_N))>u_{K_N(R)}+\mu/R$ approaches $H_N(u)$. This suffices for \cref{th:shift} since $\widetilde{\mathcal R}(\mu)\le u_{K_N(R)}+\mu/R$ for every $R>0$, also at $\mu=0$. The case $u_0=1$ in the theorem is immediate.

We use the finite linear programs of \cite[Appendices~A.3--A.5]{D}, based on the stopping construction of Paccagnan and Tirlea \cite[Construction~5]{PT}. We recall how their outcomes are determined. For $h$ equiprobable labels put $a_j=\lfloor hu_j\rfloor+1+j$ for $0\le j\le m$, with $h$ large enough that $\lfloor hu_m\rfloor+1\le h-N$. At level $j$ a decision accepts all labels above $a_j$ and exactly $j$ chosen exceptions among $[a_j]$. Lower levels are preferred, and a last decision accepts everything. Labels above $a_m$ impose no constraint.

On a sample of distinct labels, the first feasible level is the first $j$ with at most $j$ sampled labels in $[a_j]$. At this level there are exactly $j$ such labels, since for $j>0$ infeasibility at level $j-1$ already requires $j$ labels in $[a_{j-1}]$. These $j$ labels determine the exceptions and keep all earlier levels infeasible. Removing any one of them permits level $j-1$ when $j>0$. Thus the support complexity is $j$ and the nominal risk is $v_j=(a_j-j)/h>u_j$. The probability of distinct labels and a feasible level tends to $H_N(u)$. Indeed, take the labels to be $\lceil hU_i\rceil$ for independent uniforms $U_i$. Almost surely they are eventually distinct, and some level is feasible if and only if $\lceil hU_{(j+1)}\rceil>a_j$ for some $j\le m$. Now $a_j/h\to u_j$.

By \cite[Appendix~A.4]{D}, these outcomes are realized by strictly feasible linear programs with $2m+2$ variables, independently of $h$, in which a height $v$ is maximized and the optimizer is unique on every list.

There is enough mass above $a_m$ to move a fraction $\mu/R$, since $1-a_m/h\to1-u_m>\mu/R$. For each sufficiently large $h$, choose $r>R$ so close to $R$ that
\[
                  v_j+\mu/r>u_j+\mu/R,\qquad 0\le j\le m .
\]
Place label $i$ at $3ri$ on the real line. To the original linear program maximizing $v$, add a variable $0\le y\le2$ and maximize $v-y$. At each point $3ri+r$ with $i>a_m$, impose the sole constraint $y\ge1$. All remaining points outside the original labels impose no restriction. The two parts of the problem are independent. Taking $y=3/2$ preserves strict feasibility, and the optimizer is unique on every list.

Before sampling, move a total mass $\mu/r$, taken in equal shares from the labels $i>a_m$, to their respective points $3ri+r$. This gives a law $Q$ at distance $\mu$ from the sampling law, since the cost of the move equals the increase in the mean. On every sample from the original labels we have $y=0$. All sampled labels are accepted and none is marked at radius $R$, hence $K_N(R)=s_N$. At a first feasible level $j$, the new risk is $v_j+\mu/r>u_j+\mu/R$. Letting $h$ tend to infinity proves the lower bounds, which concludes the proof. \hfill$\square$

\section{Proof of Theorem~\ref{th:two}}\label{ap:two}
\emph{The first error.} We keep the curves in \eqref{eq:two} fixed at the target size $N$ as the auxiliary sample size $m$ ranges from $0$ to $4N$. The root properties used below are verified at the end of the proof. We say that an error occurs at $t$ if the count $k$ is at most $N$ and $F_{x_m}(t)\notin[l_k,u_k]$. Almost surely, every sublist has a unique support, since there are finitely many sublists.

For a list $T$ of length $j\le N$ with unique support $A$, put $x=x(T)$ and $I_T=\{t:A\cup J_t(T)=[j]\}$. We call $T$ \emph{admissible} if an error occurs in $I_T$ and none occurs at a smaller count. If $F_x(t)<l_j$ somewhere in $I_T$, put $I'_T=I_T$. Otherwise put $I'_T=\{t\in I_T:F_x(t)>u_j\}$. For admissible $T$, let $E_T^*=\bigcap_{t\in I'_T} E_t(x)$ and $\theta_T=1-P(E_T^*)$. By nesting and continuity of probability along decreasing sequences, $P(E_T^*)=\inf_{t\in I'_T} F_x(t)$. Thus $\theta_T>1-l_j$ in the first case and $\theta_T\le1-u_j$ with $u_j<1$ in the second. In either case $\pi_j(\theta_T)\ge0$. For measurability, we use a countable dense set as in Appendix~\ref{ap:transfer}, adding the endpoints of each count interval and of $I'_T$ whenever attained. These endpoints are measurable by monotonicity.

On a sample $S_m$ with an error let $j$ be the smallest erroneous count. By nesting, the set $A\cup J_t(S_m)$, with $A$ the support, is the same at all test levels with this count. We denote it by $\sigma(S_m)$. For $0\le j\le\min\{m,N\}$ we claim that, up to null sets,
\begin{equation}\label{eq:sel}
 \sigma(S_m)=[j]\quad\Longleftrightarrow\quad S_j\ \text{is admissible and } Z_i\notin E^*_{S_j}\ \text{for } j<i\le m .
\end{equation}
If $\sigma(S_m)=[j]$, the sublist $S_j$ gives the same decision, with the same support. At an erroneous $t$ of count $j$ and at all smaller levels, no outside observation is marked. Therefore the counts agree through $t$, where the count on $S_j$ reaches its maximum. Thus $S_j$ is admissible, $t\in I'_{S_j}$ and the outside observations avoid $E^*_{S_j}$.

Conversely, for each outside observation choose a level in $I'_{S_j}$ at which it is unmarked. We also include a level giving an error in $I'_{S_j}$, choosing a lower error if one exists. At the least of these levels, say $t$, all outside observations are unmarked by nesting. The lower error persists by monotonicity of $F$, and in the other case every level in $I'_{S_j}$ gives an upper error. Since $\Fail(x(S_j))\subseteq E_t(x(S_j))$, the outside observations are accepted by $x(S_j)$. Consistency and uniqueness preserve the decision and its support. The counts agree through $t$, proving \eqref{eq:sel}.

\emph{Probability of an error.} By independence, \eqref{eq:sel} gives $\PP\{\sigma(S_m)=[j]\}=\EE[\theta^{m-j};\mathrm{adm}_j]$, where $\theta=\theta_{S_j}$ and $\mathrm{adm}_j$ denotes admissibility of $S_j$. The events $\{\sigma(S_m)=I\}$ are disjoint and by symmetry their probabilities depend only on $|I|$. Thus, the probability of an error on $S_m$ is
\[
 e_m=\sum_{j=0}^{\min\{m,N\}}\binom mj\EE[\theta^{m-j};\mathrm{adm}_j]\le1,\qquad 0\le m\le4N .
\]
Taking the expectation of $\pi_j(\theta)\ge0$ on $\mathrm{adm}_j$ and summing over $j\le N$, we obtain
\[
 e_N\le\frac{\beta}{2N}\sum_{m<N}e_m+\frac{\beta}{6N}\sum_{m=N+1}^{4N}e_m\le\beta .
\]

\emph{Robust risk.} Put $x=x_N$ and suppose that $\Fail(x)\ne\varnothing$. For $\mu>0$ we have $\risk_{P,x}(\mu)=\Lambda_\mu(F_x)$ by \cref{th:robust}(a), and the monotonicity of $\Lambda_\mu$ gives both bounds. At each $R$ the expressions minimized in \eqref{eq:Lambda} for $H=G$ and $H=L$ differ by the average of $G-L$ over $(0,R)$, hence by at most $\max_j(u_j-l_j)$. Taking infima and capping at one does not increase this difference.

\emph{Width.} Put $p=j/N$, $\delta=\sqrt{\log(12N/\beta)/(2N)}$ and $q=e^{-2N\delta^2}=\beta/(12N)$. Let $X_m$ count successes in $m$ independent Bernoulli trials of parameter $v$ and put $b_m=\PP\{X_m=j\}$. Multiplying \eqref{eq:two} at $\theta=1-v$ by $v^j$ turns each $\binom mj\theta^{m-j}$ into $b_m$. At $v=p$, comparison of consecutive terms shows that $b_m\le b_N$ for all $m$. Hence $\pi_j(1-p)<0$, since the positive weights sum to at most $\beta$. This includes $\pi_0(1)=\beta-1$.

For $j<N$ the constant and leading coefficients of $\pi_j$ are positive. The two sign changes allow at most two positive roots by Descartes' rule, so the sign at $1-p$ gives exactly two, both simple. Also $\pi_N$ increases strictly from $-1$ to infinity on $[0,\infty)$. Since $\pi'_j=(j+1)\pi_{j+1}$, Rolle's theorem gives a root of $\pi_{j+1}$ between the roots of $\pi_j$. If $j+1<N$, there is another in $(0,\theta_j^-)$ since $\pi'_j(0)>0$ and $\pi'_j(\theta_j^-)<0$. Thus both curves are nondecreasing.

For $v>0$, summing over the time of the $(j+1)$st success shows that $v\sum_{m\ge n}b_m=\PP\{X_n\le j\}$. At $v=p+\delta\le1$, Hoeffding's inequality gives $b_N\le q$ and $v\sum_{m<N}b_m=\PP\{X_N>j\}\ge1-q$, hence $\pi_j(1-v)\ge0$. If $p\ge2\delta$, set $v=p-\delta$. Again $b_N\le q$. Since $(j+1)/(N+1)-v\ge\delta$ and $v-j/(4N+1)\ge\delta/2$, the same inequality gives
\[
 v\sum_{m=N+1}^{4N} b_m
 =1-\PP\{X_{N+1}\ge j+1\}-\PP\{X_{4N+1}\le j\}\ge1-2q .
\]
Thus $\pi_j(1-v)\ge0$ since $\beta(1-2q)/(6N)\ge q$. Comparing signs gives $u_j\le p+\delta$ and, for $p\ge2\delta$, $l_j\ge p-\delta$. Otherwise $l_j\ge0>p-2\delta$. Therefore $u_j-l_j\le3\delta$, which concludes the proof. \hfill$\square$

\end{APPENDICES}

\subsection*{Use of generative artificial intelligence}
OpenAI's ChatGPT (Astra 6.3) and Anthropic's Claude (Opus 5.5) were used as assistants for literature searches, for developing and checking mathematical arguments and numerical examples, and for revising the text. 
All statements, proofs and numerical values were verified by the author, who takes full responsibility for the content of the manuscript. No AI tool is credited with authorship.

\subsection*{Declarations}
This research received no specific funding. The author declares no competing interests.

\end{document}